\documentclass[11pt,a4paper,reqno]{amsart}
\usepackage[T1]{fontenc}
\usepackage{newtxtext}
\usepackage{mathtools}
\usepackage{newtxmath}
\usepackage{microtype}
\usepackage{needspace}
\usepackage[a4paper,textwidth=157mm,textheight=232mm,centering,headsep=8mm]{geometry}
\usepackage{xcolor}
\definecolor{linkink}{RGB}{21,61,93}
\usepackage[unicode=true,bookmarksnumbered=true,colorlinks=true,
  linkcolor=linkink,citecolor=linkink,urlcolor=linkink]{hyperref}
\hypersetup{pdftitle={Classification of positive solutions to the anisotropic doubly critical equation},
  pdfauthor={Yuan Li},pdfsubject={Nonlinear elliptic equations},
  pdfkeywords={anisotropic p-Laplacian, Hardy potential, symmetry, torsion function}}
\allowdisplaybreaks[1]
\numberwithin{equation}{section}
\newtheorem{theorem}{Theorem}[section]
\newtheorem{proposition}[theorem]{Proposition}
\newtheorem{lemma}[theorem]{Lemma}
\newtheorem{corollary}[theorem]{Corollary}
\newtheorem{previousresult}{Theorem}

\theoremstyle{definition}
\newtheorem*{definition}{Definition}
\theoremstyle{remark}
\newtheorem{remark}[theorem]{Remark}

\newcommand{\R}{\mathbb R}
\newcommand{\RN}{\mathbb R^N}
\newcommand{\Dsp}{\mathcal D^{1,p}(\RN)}
\newcommand{\loc}{\mathrm{loc}}
\newcommand{\dA}{\,dA_H}
\newcommand{\dS}{\,dS}
\newcommand{\dx}{\,dx}
\newcommand{\ds}{\,ds}
\newcommand{\eps}{\varepsilon}
\newcommand{\nH}{\mathbf n}
\newcommand{\Id}{\mathrm{Id}}
\newcommand{\Tors}{\mathcal T}
\newcommand{\Gap}{\mathcal G}
\newcommand{\En}{\mathcal E}
\newcommand{\Sc}{\mathcal S_{\gamma,H}}
\newcommand{\Wulff}{\mathcal W}
\DeclareMathOperator{\Div}{div}
\DeclareMathOperator{\tr}{tr}
\DeclareMathOperator{\supp}{supp}

\title[The anisotropic doubly critical equation]{Classification of positive solutions to the\\
  anisotropic doubly critical equation}
\author{Yuan Li}
\address{School of Mathematics and Statistics, Yunnan University,
Kunming, Yunnan 650504, P. R. China}
\email{liyuan5397@163.com}
\date{}

\begin{document}
\begin{abstract}
In this paper, we study the following anisotropic doubly critical equation
\[
-\Delta_p^H u-\frac{\gamma}{[H^\circ(x)]^p}u^{p-1}
=u^{p^*-1}
\quad \text{in } \mathbb{R}^N,
\]
where $1<p<N$, $p^*=\frac{Np}{N-p}$ is the critical Sobolev exponent,
$0<\gamma<\left(\frac{N-p}{p}\right)^p$, and
\[
\Delta_p^H u=\operatorname{div}
\big(H^{p-1}(Du)DH(Du)\big)
\]
is the anisotropic $p$-Laplace operator associated with a uniformly
convex norm $H$, whose dual norm is denoted by $H^\circ$.
By developing a level-set approach based on anisotropic torsion
functions and volume-preserving variations, we prove that every
positive weak solution $u\in\mathcal{D}^{1,p}(\mathbb{R}^N)$
is radially symmetric with respect to $H^\circ$ about the origin
and strictly decreasing in the radial direction.
Furthermore, by analyzing the corresponding radial ordinary
differential equation, we establish the uniqueness of positive
solutions up to dilation. As a consequence, every positive
finite-energy solution attains the best constant in the
anisotropic Hardy--Sobolev inequality.
\end{abstract}
\maketitle
\setlength{\abovedisplayskip}{4.5pt plus 2.5pt minus 2pt}
\setlength{\belowdisplayskip}{\abovedisplayskip}
\setlength{\abovedisplayshortskip}{0pt plus 2pt}
\setlength{\belowdisplayshortskip}{2.5pt plus 2pt minus 1pt}
\markboth{Yuan Li}{The anisotropic doubly critical equation}

\section{Introduction}\label{sec:intro}

In this paper, we are concerned with the following anisotropic doubly critical equation
\begin{equation}\label{eq:main}
 -\Delta_p^H u-\frac{\gamma}{[H^\circ(x)]^p}u^{p-1}
 =u^{p^*-1}\quad\text{in }\RN,\qquad u\in\Dsp,
\end{equation}
where $N\ge2$, $1<p<N$, $p^*=\frac{Np}{N-p}$ is the critical
Sobolev exponent and $0<\gamma<\left(\frac{N-p}{p}\right)^p$.
Here $\Dsp$ denotes the homogeneous Sobolev space
\[
 \Dsp:=\left\{v\in L^{p^*}(\RN):
 |Dv|\in L^p(\RN)\right\},
\]
and $\Delta_p^H$ is the Finsler or anisotropic $p$-Laplace
operator defined by
\[
 \Delta_p^H u:=\Div\big(H^{p-1}(Du)DH(Du)\big)
 =\Div A_p(Du),
\]
where, for any $k>1$,
\[
 A_k(\xi):=D\left(\frac{H^k}{k}\right)(\xi)
 =H^{k-1}(\xi)DH(\xi),\qquad \xi\ne0,
\]
with $A_k(0)=0$. Throughout this paper, $H:\RN\to[0,+\infty)$ is a convex
function satisfying the following assumptions:
\begin{itemize}
 \item[--] $H\in C^2(\RN\setminus\{0\})$.

 \item[--] $H(t\xi)=|t|H(\xi)$ for all $t\in\R$ and $\xi\in\RN$.

 \item[--] There exist constants $0<C_1\le C_2<\infty$ such that
 \[
 C_1|\xi|\le H(\xi)\le C_2|\xi|
 \quad\text{for all }\xi\in\RN.
 \]

 \item[--] There exist constants
 $0<\lambda_0\le\Lambda_0<\infty$ such that
 \begin{equation}\label{eq:ell}
 \lambda_0\Id\le D^2\left(\frac{H^2}{2}\right)(\xi)
 \le\Lambda_0\Id
 \quad\text{for all }\xi\in\RN\setminus\{0\}.
 \end{equation}
\end{itemize}

Let $H^\circ$ be the support function of the convex set
$K:=\{\xi\in\RN:H(\xi)<1\}$, namely,
\[
 H^\circ(x):=\sup_{\xi\in K}\langle x,\xi\rangle,
 \qquad x\in\RN,
\]
where $\langle\cdot,\cdot\rangle$ denotes the Euclidean inner
product in $\RN$. Then $H^\circ$ is the dual norm of $H$
and satisfies
\[
 H^\circ(tx)=|t|H^\circ(x),\qquad
 \frac{1}{C_2}|x|\le H^\circ(x)\le\frac{1}{C_1}|x|
\]
for all $t\in\R$ and $x\in\RN$.
For any $R>0$ and $x_0\in\RN$, we denote by
\[
 \Wulff_R(x_0):=\{x\in\RN:H^\circ(x-x_0)<R\}
\]
the Wulff ball of radius $R$ centered at $x_0$.
For simplicity, we write $\Wulff_R=\Wulff_R(0)$ and
$r(x)=H^\circ(x)$.

It is well known that the anisotropic Hardy inequality
\cite{EMSV}
\[
 \left(\frac{N-p}{p}\right)^p
 \int_{\RN}\frac{|v|^p}{[H^\circ(x)]^p}\dx
 \le\int_{\RN}H^p(Dv)\dx
 \quad\text{for all }v\in\Dsp
\]
holds with the optimal constant $\left(\frac{N-p}{p}\right)^p$.
Notice that both the anisotropic Hardy and Sobolev inequalities
are invariant under the dilation
\[
 T_\lambda u(x):=\lambda^{\frac{N-p}{p}}u(\lambda x),
 \qquad \lambda>0.
\]
This common scaling invariance accounts for the double
criticality of \eqref{eq:main}.

A typical example of $H$ is the ellipsoidal norm
\[
 H(\xi)=\langle M\xi,\xi\rangle^{\frac{1}{2}},
 \qquad
 H^\circ(x)=\langle M^{-1}x,x\rangle^{\frac{1}{2}},
\]
where $M$ is a symmetric positive definite matrix.
In this case, the change of variables $x=M^{\frac{1}{2}}y$
reduces \eqref{eq:main} to the corresponding Euclidean equation.
In particular, when $M=\Id$, we have $H(\xi)=|\xi|$,
$H^\circ(x)=|x|$ and
\[
 \Delta_p^H u=\Delta_p u:=\Div(|Du|^{p-2}Du).
\]
If, in addition, $p=2$ and $N\ge3$, we arrive at the classical
doubly critical equation
\begin{equation}\label{eq:laplace}
 -\Delta u-\frac{\gamma}{|x|^2}u=u^{2^*-1}
 \quad\text{in }\RN,\qquad
 2^*=\frac{2N}{N-2}.
\end{equation}
We first consider the case $\gamma=0$, for which
\eqref{eq:laplace} reduces to the classical critical equation
\begin{equation}\label{eq:laplace-zero}
 -\Delta u=u^{2^*-1}\quad\text{in }\RN.
\end{equation}
Aubin \cite{Aubin} and Talenti \cite{Talenti} independently
determined the best constant in the Sobolev inequality and
obtained a family of extremal functions which, after normalization,
are solutions of \eqref{eq:laplace-zero} given by
\[
 u_{\lambda,x_0}(x)
 =[N(N-2)]^{\frac{N-2}{4}}
 \left(\frac{\lambda}{1+\lambda^2|x-x_0|^2}\right)^{\frac{N-2}{2}},
 \qquad \lambda>0,\quad x_0\in\RN.
\]
By means of the moving plane method, Gidas, Ni and Nirenberg
\cite{GNN} established the radial symmetry of positive solutions
under the decay assumption
\[
 u(x)=O(|x|^{2-N})\quad\text{as }|x|\to\infty.
\]
Subsequently, Caffarelli, Gidas and Spruck
\cite{CGS} completely classified all positive
classical solutions of \eqref{eq:laplace-zero} without any
decay assumption at infinity, showing that every such solution
is of the form $u_{\lambda,x_0}$. The above classification result was also established by Chen and Li \cite{CL}.

When $0<\gamma<\frac{(N-2)^2}{4}$, the presence of the Hardy
potential breaks the translation invariance of \eqref{eq:laplace}.
In this case, Terracini \cite{Terracini} established the following
classification result.

\Needspace*{10\baselineskip}
\begin{previousresult}\label{thm:terracini}
Let $N\ge3$ and $0<\gamma<\frac{(N-2)^2}{4}$.
Then every positive weak solution
$u\in\mathcal D^{1,2}(\RN)$ of \eqref{eq:laplace}
is given by
\[
 u(x)=\lambda^{\frac{N-2}{2}}U_\gamma(\lambda x),
 \qquad \lambda>0,
\]
where
\[
 U_\gamma(x)=
 \frac{[N(N-2)\nu^2]^{\frac{N-2}{4}}}
 {\left(|x|^{1-\nu}+|x|^{1+\nu}\right)^{\frac{N-2}{2}}},
 \qquad
 \nu=\sqrt{1-\frac{4\gamma}{(N-2)^2}}.
\]
\end{previousresult}
\noindent In particular, for $\gamma$ in this range, all positive finite-energy solutions of
\eqref{eq:laplace} are radially symmetric about the origin,
strictly radially decreasing and unique up to dilation.
Moreover, setting
\[
 \mu_1=\frac{N-2}{2}(1-\nu),\qquad
 \mu_2=\frac{N-2}{2}(1+\nu),
\]
we have
\[
 \begin{cases}
 \displaystyle\lim_{|x|\to0}|x|^{\mu_1}U_\gamma(x)
 =[N(N-2)\nu^2]^{\frac{N-2}{4}},\\[3mm]
 \displaystyle\lim_{|x|\to\infty}|x|^{\mu_2}U_\gamma(x)
 =[N(N-2)\nu^2]^{\frac{N-2}{4}}.
 \end{cases}
\]
Furthermore, $U_\gamma\to u_{1,0}$ in
$C_{\loc}^2(\RN\setminus\{0\})$ as $\gamma\to0^+$.

\medskip
The above classification results have been extended to the
quasilinear case. More precisely, we consider the following
doubly critical equation involving the $p$-Laplacian
\begin{equation}\label{eq:euclidean}
 -\Delta_p u-\frac{\gamma}{|x|^p}u^{p-1}
 =u^{p^*-1}\quad\text{in }\RN,\qquad 1<p<N.
\end{equation}
When $\gamma=0$, equation \eqref{eq:euclidean} reduces to
\begin{equation}\label{eq:euclidean-zero}
 -\Delta_p u=u^{p^*-1}\quad\text{in }\RN.
\end{equation}
The classification of positive radial solutions of
\eqref{eq:euclidean-zero} was established by Guedda and
V\'eron \cite{GV}. In the singular case $1<p<2$,
Damascelli, Merch\'an, Montoro and Sciunzi \cite{DMMS}
proved the radial symmetry of positive finite-energy solutions
under the additional assumption $p^*\ge2$.
Subsequently, V\'etois \cite{Vetois}
extended the classification result to the whole range $1<p<2$.
The degenerate case $2<p<N$ was settled by Sciunzi
\cite{Sciunzi}, completing the classification of positive
finite-energy solutions for all $1<p<N$. More precisely, every positive weak solution $u\in\Dsp$
of \eqref{eq:euclidean-zero} is of the form
\[
 u(x)=C_{N,p}
 \left(\frac{\lambda}
 {1+(\lambda|x-x_0|)^{\frac{p}{p-1}}}\right)^{\frac{N-p}{p}},
 \qquad \lambda>0,\quad x_0\in\RN,
\]
where
\[
 C_{N,p}=\left[
 N\left(\frac{N-p}{p-1}\right)^{p-1}
 \right]^{\frac{N-p}{p^2}}.
\]
More recently, Zhang \cite{Zhang} obtained
the complete classification of positive entire weak solutions
of \eqref{eq:euclidean-zero} without the finite-energy assumption.

When $0<\gamma<\left(\frac{N-p}{p}\right)^p$, Abdellaoui, Felli and Peral
\cite{AFP} established the uniqueness of positive
radial solutions of \eqref{eq:euclidean} in $\Dsp$ up to
dilation. Later, He and Xiang \cite[Theorem~1.4]{HX}
extended this uniqueness result to a more general class of
singular quasilinear elliptic equations. The radial symmetry of arbitrary positive finite-energy solutions of \eqref{eq:euclidean} was subsequently established
by Oliva, Sciunzi and Vaira \cite{OSV}.
Combining the moving plane method with the asymptotic estimates
for solutions and their gradients obtained by Xiang
\cite{Xiang,XiangGrad}, they proved that every positive weak
solution $u\in\Dsp$ of \eqref{eq:euclidean} is radially symmetric
about the origin and radially decreasing.
Consequently, every positive finite-energy solution of
\eqref{eq:euclidean} with $0<\gamma<\left(\frac{N-p}{p}\right)^p$ is given by
\[
 u(x)=\lambda^{\frac{N-p}{p}} U(\lambda|x|),\qquad \lambda>0,
\]
where $U$ is a fixed positive radial profile satisfying
\[
 -\left(r^{N-1}|U'|^{p-2}U'\right)'
 =r^{N-1}\left(
 \frac{\gamma}{r^p}U^{p-1}+U^{p^*-1}
 \right),\qquad r>0.
\]
\medskip
A natural question is whether the above classification results
remain valid in the anisotropic setting. In this case, a function
$u$ is said to be radially symmetric with respect to $H^\circ$
about $x_0\in\RN$ if it depends only on $H^\circ(x-x_0)$.
Before proceeding, we recall the notion of weak solutions
to \eqref{eq:main}.

\begin{definition}
A positive function $u\in\Dsp$ is called a weak solution of \eqref{eq:main} if
\begin{equation}\label{eq:weak}
 \int_{\RN}A_p(Du)\cdot D\eta\dx
 =\int_{\RN}\left(
 \frac{\gamma}{[H^\circ(x)]^p}u^{p-1}
 +u^{p^*-1}\right)\eta\dx
\end{equation}
for all $\eta\in C_c^\infty(\RN)$.
\end{definition}

 When $\gamma=0$, equation \eqref{eq:main} reduces to the
anisotropic critical Sobolev equation
\begin{equation}\label{eq:anisotropic-zero}
 -\Delta_p^H u=u^{p^*-1}\quad\text{in }\RN.
\end{equation}
By means of integral identities, Ciraolo, Figalli and
Roncoroni \cite{CFR} established the classification
of positive finite-energy solutions to the corresponding
problem in convex cones. In particular, they proved that every
positive weak solution $u\in\Dsp$ of
\eqref{eq:anisotropic-zero} is of the form
\[
 u(x)=C_{N,p}
 \left(\frac{\lambda}
 {1+(\lambda H^\circ(x-x_0))^{\frac{p}{p-1}}}\right)^{\frac{N-p}{p}},
 \qquad \lambda>0,\quad x_0\in\RN.
\]
More recently, Antonini, Ciraolo and Gatti \cite{ACG}
provided a shorter proof of this classification result.
In a recent preprint, Le \cite{Le} further
extended the classification to positive entire weak solutions
without the finite-energy assumption.

When $0<\gamma<\left(\frac{N-p}{p}\right)^p$, Esposito, Montoro, Sciunzi and Vuono
\cite{EMSV} established the existence of a
positive weak solution to \eqref{eq:main} by a variational
approach. Moreover, they obtained sharp asymptotic estimates
for positive solutions and their gradients near the origin
and at infinity. More precisely, they proved the following
result.

\begin{previousresult}\label{thm:ends}
Let $u\in\Dsp$ be a positive weak solution of \eqref{eq:main}
and let $\mu_1,\mu_2$ be the two positive roots of
\[
 \mu^{p-1}\big(N-p-(p-1)\mu\big)=\gamma,
 \qquad 0<\mu_1<\frac{N-p}{p}<\mu_2.
\]
Then there exist positive constants $c_0,C_0$ and
$0<R_1<1<R_2$ such that
\begin{equation}\label{eq:asymp}
 \begin{cases}
 \displaystyle
 \frac{c_0}{r^{\mu_i}}\le u(x)
 \le\frac{C_0}{r^{\mu_i}},\\[3mm]
 \displaystyle
 \frac{c_0}{r^{\mu_i+1}}\le |Du(x)|
 \le\frac{C_0}{r^{\mu_i+1}},
 \end{cases}
\end{equation}
where $i=1$ for $0<r<R_1$ and $i=2$ for $r>R_2$.
\end{previousresult}
\noindent Notice that, when $p=2$, the exponents $\mu_1$ and $\mu_2$
in Theorem~\ref{thm:ends} coincide with those obtained in
Theorem~\ref{thm:terracini}. A crucial ingredient in the proof
of Theorem~\ref{thm:ends} is the classification of positive
solutions to the homogeneous equation
\begin{equation}\label{eq:homogeneous}
 -\Delta_p^H v-\frac{\gamma}{[H^\circ(x)]^p}v^{p-1}
 =0\quad\text{in }\RN\setminus\{0\}.
\end{equation}
Indeed, Esposito et al.~\cite{EMSV} proved that
if a positive weak solution
$v\in C_{\loc}^{1,\delta}(\RN\setminus\{0\})$ of
\eqref{eq:homogeneous} satisfies
\[
 \frac{c}{r^{\mu_i}}\le v(x)\le\frac{C}{r^{\mu_i}},
 \qquad |Dv(x)|\le\frac{C}{r^{\mu_i+1}}
 \quad\text{in }\RN\setminus\{0\}
\]
for some fixed $i\in\{1,2\}$ and positive constants $c,C$,
then
\[
 v(x)=\frac{C_0}{[H^\circ(x)]^{\mu_i}}
 \quad\text{for some }C_0>0.
\]

However, for the doubly critical equation \eqref{eq:main},
the presence of the critical nonlinearity leads to different
asymptotic behaviors at the origin and at infinity.
Furthermore, the lack of reflection invariance of the general
anisotropic $p$-Laplacian prevents a direct application of
the moving plane method. In view of the aforementioned results, it is natural to ask
whether every positive finite-energy solution of
\eqref{eq:main} is radially symmetric with respect to
$H^\circ$ about the origin and whether such solutions are
unique up to dilation, as in the Euclidean case.

The main purpose of this paper is to give an affirmative
answer to these questions. Our main result reads as follows.

\begin{theorem}\label{thm:main}
Let $1<p<N$, $0<\gamma<\left(\frac{N-p}{p}\right)^p$ and assume that $H$ satisfies
\eqref{eq:ell}. Then every positive weak solution $u\in\Dsp$
of \eqref{eq:main} is radially symmetric with respect to
$H^\circ$ about the origin and strictly decreasing in the
radial direction. Moreover, all such solutions are given by
\begin{equation}\label{eq:family}
 u_\lambda(x)=\lambda^{\frac{N-p}{p}}U\big(\lambda H^\circ(x)\big),
 \qquad \lambda>0,
\end{equation}
where $U\in C^1(0,\infty)$ is the unique positive radial
profile normalized by
\[
 \max_{t>0}t^{\frac{N-p}{p}}U(t)=U(1).
\]
In particular, $U'(t)<0$ for all $t>0$ and
\begin{equation}\label{eq:normal}
 U(1)=\left[
 \frac{p^*}{p}\left(\left(\frac{N-p}{p}\right)^p-\gamma\right)
 \right]^{\frac{1}{p^*-p}},
 \qquad U'(1)=-\frac{N-p}{p}U(1).
\end{equation}
\end{theorem}

As an application of Theorem~\ref{thm:main}, we obtain
a variational characterization of positive solutions to
\eqref{eq:main}. Let $\Sc$ denote the best constant in the
anisotropic Hardy--Sobolev inequality, namely,
\begin{equation}\label{eq:constant}
 \Sc:=
 \inf_{v\in\Dsp\setminus\{0\}}
 \frac{\displaystyle\int_{\RN}\left(
 H^p(Dv)-\frac{\gamma|v|^p}{[H^\circ(x)]^p}
 \right)\dx}
 {\displaystyle\left(\int_{\RN}|v|^{p^*}\dx
 \right)^{\frac{p}{p^*}}}.
\end{equation}
The energy functional associated with \eqref{eq:main}
is given by
\[
 \mathcal J_{\gamma,H}(v)
 :=\frac{1}{p}\int_{\RN}\left(
 H^p(Dv)-\frac{\gamma|v|^p}{[H^\circ(x)]^p}
 \right)\dx
 -\frac{1}{p^*}\int_{\RN}|v|^{p^*}\dx.
\]
Then we have the following result.

\begin{corollary}\label{cor:extremal}
Every positive weak solution $u\in\Dsp$ of \eqref{eq:main}
attains $\Sc$ and is a ground state solution. Moreover,
\[
 \mathcal J_{\gamma,H}(u)
 =\frac{1}{N}\int_{\RN}u^{p^*}\dx
 =\frac{1}{N}\Sc^{\frac{N}{p}}.
\]
\end{corollary}

We briefly describe the main difficulties in the proof of
Theorem~\ref{thm:main} and the ideas developed to overcome them.
The first difficulty arises from the lack of reflection
invariance of the anisotropic $p$-Laplacian, which prevents
a direct application of the moving plane method.
On the other hand, the convex symmetrization established by
Alvino et al.~\cite{AFLT} provides an effective approach to
the symmetry of minimizers of \eqref{eq:constant}. However,
an arbitrary positive solution of \eqref{eq:main} is merely
known a priori to be a critical point of the associated
quotient. Hence, the equality cases in the corresponding
rearrangement inequalities cannot be directly applied.
To overcome this difficulty, we develop a level-set approach
based on anisotropic torsion functions and volume-preserving
variations. More precisely, for each smooth superlevel set
$\Omega$, we introduce the auxiliary problem
\[
 \begin{cases}
 -\Delta_2^H\phi=N &\text{in }\Omega,\\
 \phi=0 &\text{on }\partial\Omega,
 \end{cases}
\]
and construct the divergence-free vector field
\[
 V(x)=-A_2(D\phi(x))-x.
\]
A key observation is that the first variation of the Hardy
potential along this vector field yields a quantitative
estimate measuring the deviation of $\Omega$ from a Wulff
ball centered at the origin.
Another difficulty lies in estimating the variation of the
anisotropic Dirichlet integral, since the torsion function
depends on the geometry of the superlevel sets and the
anisotropic mean curvature has no definite sign.
To address this issue, we introduce a suitable $P$-function
associated with the torsion problem and exploit the properties
of the linearized operator. This enables us to derive a
differential identity in which the curvature terms cancel
exactly, leaving two nonnegative remainder terms, without
any convexity or connectedness assumption on the superlevel
sets.
Furthermore, the degenerate or singular nature of the
anisotropic $p$-Laplacian creates additional difficulties
in extending the above arguments to weak solutions.
For this purpose, we establish a weighted approximation
result and justify the integration across critical values.
Combining the asymptotic estimates in Theorem~\ref{thm:ends}
with the double criticality of \eqref{eq:main}, we obtain
the cancellation of the volume terms. By testing the
resulting inequality against divergence-free vector fields,
we finally deduce that
\[
 Du(x)\parallel DH^\circ(x)
 \quad\text{for all }x\in\RN\setminus\{0\},
\]
which establishes the anisotropic radial symmetry of $u$.
The strict radial monotonicity and uniqueness up to dilation
then follow from the corresponding radial ordinary differential
equation and the Emden--Fowler transformation.

The paper is organized as follows. In Section~\ref{sec:prelim},
we establish several preliminary estimates and integral
identities associated with the anisotropic torsion problem,
together with a weighted approximation result.
Section~\ref{sec:proof} is devoted to the proofs of
Theorem~\ref{thm:main} and Corollary~\ref{cor:extremal}.

\section{Preliminaries}\label{sec:prelim}
In this section, we establish some preliminary results needed
for the proof of Theorem~\ref{thm:main}. We first derive several
estimates for the anisotropic torsion function and then establish
a flux identity on superlevel sets. Finally, we prove a weighted
approximation result which allows us to extend these estimates
to weak solutions of \eqref{eq:main}.

\subsection{The torsion problem and the Hardy weight}\label{sec:torsion}

Let $A=A_2$ and $\rho=\frac{r^2}{2}$.
By the Legendre duality between $\frac{H^2}{2}$ and $\rho$,
we have
\begin{equation}\label{eq:dual}
 A(D\rho(x))=x,\qquad H(Dr(x))=1,\qquad
 DH(Dr(x))=\frac{x}{r(x)}
 \quad\text{for }x\ne0.
\end{equation}
Moreover, it follows from \eqref{eq:ell} that, for any
$\xi,\zeta\in\RN$,
\begin{equation}\label{eq:monotone}
 \begin{aligned}
 (A(\xi)-A(\zeta))\cdot(\xi-\zeta)
 &\ge\lambda_0|\xi-\zeta|^2,\\
 |A(\xi)-A(\zeta)|
 &\le\Lambda_0|\xi-\zeta|.
 \end{aligned}
\end{equation}
Consequently, $D\rho=A^{-1}$ is globally Lipschitz and
$r\in C^2(\RN\setminus\{0\})$.

Until Subsection~\ref{sec:approx}, we further assume that
$H\in C^\infty(\RN\setminus\{0\})$.
Let $\Omega\subset\RN$ be a bounded open set with smooth boundary,
possibly disconnected. We consider the anisotropic torsion problem
\begin{equation}\label{eq:torsion}
 \begin{cases}
 -\Div A(D\phi)=N &\text{in }\Omega,\\
 \phi=0 &\text{on }\partial\Omega.
 \end{cases}
\end{equation}
By \eqref{eq:monotone}, problem \eqref{eq:torsion} admits a unique
weak solution $\phi\in H_0^1(\Omega)$. In particular, when
$\Omega=\Wulff_R(y)$, it follows from \eqref{eq:dual} that
\[
 \phi(x)=\frac{R^2-r^2(x-y)}{2}.
\]
Hence, by the comparison principle,
\begin{equation}\label{eq:ball}
 \phi>0\quad\text{in }\Omega,\qquad
 \phi(x)\le\frac{R^2}{2}-\rho(x)
 \quad\text{if }\Omega\subset\Wulff_R.
\end{equation}

By \cite[Lemma~3.1 and its proof]{BC}, applied to each connected
component of $\Omega$ with exponent two, we have
\[
 \phi\in W^{2,2}(\Omega)\cap C^{1,\delta}(\overline{\Omega}),
 \qquad
 \partial_\nu\phi<0\quad\text{on }\partial\Omega
\]
for some $\delta\in(0,1)$, where $\nu$ denotes the outward unit
normal to $\partial\Omega$. Since $|D\phi|$ is bounded away from
zero near $\partial\Omega$, standard elliptic regularity implies
that $\phi$ is smooth up to the boundary in a neighborhood of
$\partial\Omega$.

Set $Y=A(D\phi)$ and denote
\[
 \nH=DH(\nu),\qquad
 dA_H=H(\nu)\dS,\qquad
 w=H(D\phi).
\]
By the homogeneity and evenness of $H$, we obtain
\[
 \begin{cases}
 \Div Y=-N &\text{in }\Omega,\\[1mm]
 Y=-w\nH,\quad \nH\cdot\nu=H(\nu)
 &\text{on }\partial\Omega.
 \end{cases}
\]
Thus, integration by parts yields, for any $h\in H^1(\Omega)$,
\begin{equation}\label{eq:flux}
 \int_{\partial\Omega}hw\dA
 =\int_\Omega\big(Nh-Y\cdot Dh\big)\dx,
 \qquad
 \int_{\partial\Omega}w\dA=N|\Omega|.
\end{equation}

We now introduce the vector field
\[
 V(x)=-A(D\phi(x))-x.
\]
In view of \eqref{eq:torsion} and \eqref{eq:flux}, we have
\begin{equation}\label{eq:speed}
 \begin{aligned}
 \Div V&=0 &&\text{in }\Omega,\\
 V_\nu:=V\cdot\nu&=wH(\nu)-x\cdot\nu
     &&\text{on }\partial\Omega.
 \end{aligned}
\end{equation}
In particular,
\[
 \int_{\partial\Omega}V_\nu\dS=0,
\]
so that the associated variation preserves volume to first order.
Moreover, if $\Omega=\Wulff_R(y)$, then $V\equiv-y$ in $\Omega$.
For the planar Euclidean counterpart of this vector field, we
refer to G\'omez-Serrano, Park, Shi and Yao
\cite[Section~2.1]{GPSY}.

We first establish the following quantitative estimate for the Hardy
weight, which plays a crucial role in the proof of Theorem~\ref{thm:main}.

\begin{proposition}\label{prop:hardy}
Let $0\in\Omega\subset\Wulff_R$ and define
\[
 \Gap_H(\Omega):=\int_{\partial\Omega}\frac{w}{r^p}\dA
 -(N-p)\int_\Omega\frac{1}{r^p}\dx.
\]
Then
\begin{equation}\label{eq:gain}
 \Gap_H(\Omega)\ge
 \frac{p\lambda_0}{R^{p+2}}
 \int_\Omega |D\phi+D\rho|^2\dx.
\end{equation}
Moreover, $\Gap_H(\Omega)=0$ if and only if $\Omega$ is a Wulff
ball centered at the origin.
\end{proposition}

\begin{proof}
By the homogeneity of $r$, we have
\[
 \Div\left(\frac{x}{r^p}\right)
 =\frac{N-p}{r^p}
 \quad\text{in }\RN\setminus\{0\}.
\]
Applying the divergence theorem to
$\Omega\setminus\overline{B_\eps(0)}$ and letting $\eps\to0^+$,
we obtain
\[
 (N-p)\int_\Omega\frac{1}{r^p}\dx
 =\int_{\partial\Omega}\frac{x\cdot\nu}{r^p}\dS,
\]
where we have used the fact that the integral over
$\partial B_\eps(0)$ is of order $O(\eps^{N-p})$.
Consequently, by \eqref{eq:speed},
\[
 \Gap_H(\Omega)
 =\int_{\partial\Omega}\frac{V_\nu}{r^p}\dS
 =-\int_{\partial\Omega}\frac{(Y+x)\cdot\nu}{r^p}\dS.
\]

Set $\Psi=\phi+\rho$. In view of \eqref{eq:ball}, we have
\[
 \begin{cases}
  0<\Psi\le\frac{R^2}{2} &\text{in }\overline{\Omega},\\[1mm]
  \Psi=\frac{r^2}{2} &\text{on }\partial\Omega.
 \end{cases}
\]
Moreover, by \eqref{eq:dual} and \eqref{eq:torsion},
\[
 Y+x=A(D\phi)-A(-D\rho),\qquad
 \Div(Y+x)=0\quad\text{in }\Omega.
\]
It follows from the divergence theorem and \eqref{eq:monotone}
that
\begin{align*}
 \Gap_H(\Omega)
 &=-\int_{\partial\Omega}
 \frac{(Y+x)\cdot\nu}{(2\Psi)^{\frac{p}{2}}}\dS\\
 &=-\int_\Omega
 \Div\left(\frac{Y+x}{(2\Psi)^{\frac{p}{2}}}\right)\dx\\
 &=p\int_\Omega
 \frac{(Y+x)\cdot D\Psi}{(2\Psi)^{\frac{p+2}{2}}}\dx\\
 &=p\int_\Omega
 \frac{\big(A(D\phi)-A(-D\rho)\big)\cdot(D\phi+D\rho)}
 {(2\Psi)^{\frac{p+2}{2}}}\dx\\
 &\ge p\lambda_0\int_\Omega
 \frac{|D\phi+D\rho|^2}{(2\Psi)^{\frac{p+2}{2}}}\dx\\
 &\ge\frac{p\lambda_0}{R^{p+2}}
 \int_\Omega|D\phi+D\rho|^2\dx,
\end{align*}
which proves \eqref{eq:gain}.

Assume now that $\Gap_H(\Omega)=0$. By \eqref{eq:gain},
\[
 D(\phi+\rho)=0\quad\text{in }\Omega.
\]
Hence, for each connected component $\Omega_i$ of $\Omega$,
there exists a constant $C_i>0$ such that
\[
 \phi(x)=C_i-\frac{r^2(x)}{2}
 \quad\text{in }\Omega_i.
\]
Since $\phi>0$ in $\Omega_i$ and $\phi=0$ on $\partial\Omega_i$,
we deduce that
\[
 \Omega_i\subset\Wulff_{\sqrt{2C_i}},
 \qquad
 \partial\Omega_i\subset\partial\Wulff_{\sqrt{2C_i}}.
\]
Thus $\Omega_i=\Wulff_{\sqrt{2C_i}}$ by connectedness of the
Wulff ball. Since all such balls contain the origin, $\Omega$
has only one connected component and is therefore a Wulff ball
centered at the origin.

Conversely, if $\Omega=\Wulff_{R_0}$ for some $R_0>0$, then
\[
 \phi(x)=\frac{R_0^2-r^2(x)}{2},
 \qquad Y=-x,
\]
which immediately yields $\Gap_H(\Omega)=0$.
\end{proof}

Let $B$ be the coefficient matrix of the linearized operator
associated with \eqref{eq:torsion}, defined by
\[
 B(x):=
 \begin{cases}
 DA(D\phi(x)) &\text{if } D\phi(x)\ne0,\\[1mm]
 \lambda_0\Id &\text{if } D\phi(x)=0.
 \end{cases}
\]
By \eqref{eq:ell}, $B$ is symmetric and satisfies
\[
 \lambda_0\Id\le B(x)\le\Lambda_0\Id
 \quad\text{in }\Omega.
\]
For any smooth extension of $\nu$ to a neighborhood of
$\partial\Omega$, we denote
\[
 S_H:=\Div(DH(\nu)),\qquad
 D_{\nH}h:=\nH\cdot Dh,
\]
where $S_H$ denotes the sum of the anisotropic principal
curvatures of $\partial\Omega$. By the homogeneity of $H$,
\[
 D^2H(\nu)\nu=0,
 \qquad
 \nu\cdot\partial_\nu(DH(\nu))=0.
\]
Hence $S_H$ is independent of the choice of the extension of $\nu$.

Motivated by the $P$-function identity in
\cite[Section~3.3]{FZ}, we establish the following lemma.

\begin{lemma}\label{lem:sqrt}
Let
\[
 P=\frac{H^2(D\phi)}{2}+\phi,
 \qquad G=\sqrt{2P}.
\]
Then $G\in H^1(\Omega)$ and
\[
 m:=\Div(BDG)\in L^1(\Omega),
 \qquad m\ge0\quad\text{a.e. in }\Omega.
\]
Moreover,
\begin{equation}\label{eq:Gtrace}
 \begin{cases}
 G=w &\text{on }\partial\Omega,\\[1mm]
 BDG\cdot\nu=(N-1-S_Hw)H(\nu)
 &\text{on }\partial\Omega.
 \end{cases}
\end{equation}
Consequently, for any $F\in H^1(\Omega)\cap L^\infty(\Omega)$
smooth up to the boundary in a neighborhood of $\partial\Omega$,
we have
\begin{equation}\label{eq:green}
 \int_\Omega BDG\cdot DF\dx
 =\int_{\partial\Omega}(N-1-S_Hw)F\dA
 -\int_\Omega mF\dx.
\end{equation}
\end{lemma}

\begin{proof}
By \eqref{eq:monotone} and the regularity of $\phi$, we have
\[
 Y=A(D\phi)\in W^{1,2}(\Omega,\RN)\cap L^\infty(\Omega,\RN).
\]
Since $DY=0$ almost everywhere on $\{Y=0\}=\{D\phi=0\}$
and $\Div Y=-N$ almost everywhere in $\Omega$, it follows that
\[
 \big|\{x\in\Omega:D\phi(x)=0\}\big|=0.
\]
Thus, by the chain rule and the homogeneity of $A$,
\[
 DY=BD^2\phi,\qquad
 BD\phi=Y,\qquad
 D\phi\cdot BD\phi=H^2(D\phi)
\]
almost everywhere in $\Omega$.

A direct computation gives
\[
 DP=D^2\phi\,Y+D\phi,
\]
and consequently,
\begin{equation}\label{eq:pquad}
 \begin{aligned}
 BDP&=(DY)Y+Y,\\
 \Div(BDP)&=\tr\big((DY)^2\big)-N.
 \end{aligned}
\end{equation}
Indeed, the second identity follows from
\[
 \Div\big((DY)Y\big)
 =\tr\big((DY)^2\big)+Y\cdot D(\Div Y)
\]
by a standard mollification argument, using $\Div Y=-N$
and the strong convergence of the mollifications in
$W_{\loc}^{1,2}(\Omega,\RN)$.

Set
\[
 M=B^{\frac{1}{2}}D^2\phi\,B^{\frac{1}{2}}+\Id.
\]
Since $M$ is symmetric and $\tr(DY)=-N$, we obtain
\begin{align*}
 \tr(M^2)
 &=\tr\big((DY)^2\big)+2\tr(DY)+N\\
 &=\tr\big((DY)^2\big)-N\\
 &=\Div(BDP).
\end{align*}
Moreover, by the Cauchy--Schwarz inequality,
\begin{align*}
 DP\cdot BDP
 &=\big|B^{\frac{1}{2}}DP\big|^2\\
 &=\big|MB^{\frac{1}{2}}D\phi\big|^2\\
 &\le\tr(M^2)\big|B^{\frac{1}{2}}D\phi\big|^2\\
 &=\tr(M^2)H^2(D\phi).
\end{align*}

In view of \eqref{eq:ball} and the Hopf boundary point lemma,
\[
 \min_{\overline{\Omega}}G>0.
\]
Hence $G\in H^1(\Omega)$ and
\begin{equation}\label{eq:m}
 \begin{aligned}
 m=\Div(BDG)
 &=\Div\left(\frac{BDP}{G}\right)\\
 &=\frac{\tr(M^2)}{G}
   -\frac{DP\cdot BDP}{G^3}\\
 &\ge\frac{G^2-H^2(D\phi)}{G^3}\tr(M^2)\\
 &=\frac{2\phi}{G^3}\tr(M^2)\ge0.
 \end{aligned}
\end{equation}
The above identities hold in the distributional sense by testing
\eqref{eq:pquad} with $\frac{\zeta}{G}$,
$\zeta\in C_c^\infty(\Omega)$, through a uniformly bounded
$H^1$-approximation by smooth functions of compact support.
Since $BDP\in L^2(\Omega,\RN)$ and $\tr(M^2)\in L^1(\Omega)$,
we conclude that $m\in L^1(\Omega)$.

It remains to establish \eqref{eq:Gtrace}.
Extending $\nu$ to a neighborhood of $\partial\Omega$ by
\[
 \nu=-\frac{D\phi}{|D\phi|},
\]
we have $Y=-H(D\phi)\nH$. It follows from
\eqref{eq:torsion} that
\[
 \begin{cases}
 D_{\nH}H(D\phi)=N-S_Hw &\text{on }\partial\Omega,\\[1mm]
 D_{\nH}\phi=-w &\text{on }\partial\Omega.
 \end{cases}
\]
Since $G=w>0$ on $\partial\Omega$, we deduce that
\begin{align*}
 D_{\nH}G
 &=\frac{H(D\phi)D_{\nH}H(D\phi)+D_{\nH}\phi}{G}\\
 &=\frac{w(N-S_Hw)-w}{w}\\
 &=N-1-S_Hw.
\end{align*}
On the other hand, the homogeneity and evenness of $H$ yield
\[
 B\nu=H(\nu)\nH\quad\text{on }\partial\Omega.
\]
Consequently,
\[
 BDG\cdot\nu
 =DG\cdot B\nu
 =H(\nu)D_{\nH}G
 =(N-1-S_Hw)H(\nu),
\]
which proves \eqref{eq:Gtrace}.

Finally, by a standard cutoff argument and integration by parts,
we obtain
\begin{align*}
 \int_\Omega BDG\cdot DF\dx
 &=\int_{\partial\Omega}FBDG\cdot\nu\dS
   -\int_\Omega F\Div(BDG)\dx\\
 &=\int_{\partial\Omega}(N-1-S_Hw)F\dA
   -\int_\Omega mF\dx.
\end{align*}
This completes the proof.
\end{proof}

\subsection{Superlevel sets and differentiation of boundary fluxes}
\label{sec:flux}

Let $v\in C_c^\infty(\RN)$ and let $s\in(0,\max v)$ be a regular
value of $v$. Set
\[
 \Omega_s:=\{x\in\RN:v(x)>s\},\qquad
 b:=H(Dv),\qquad f_v:=-\Div A_p(Dv)
 \quad\text{in }\{Dv\ne0\}.
\]
Let $\phi_s$ be the unique solution of \eqref{eq:torsion} in
$\Omega_s$ and denote $w_s=H(D\phi_s)|_{\partial\Omega_s}$.
In a neighborhood of $\partial\Omega_s$, we have
\[
 \nu=-\frac{Dv}{|Dv|},\qquad
 D_{\nH}v=-b,\qquad A_p(Dv)=-b^{p-1}\nH.
\]
Consequently,
\begin{equation}\label{eq:curvature}
 f_v=\Div(b^{p-1}\nH)
 =(p-1)b^{p-2}D_{\nH}b+S_Hb^{p-1}.
\end{equation}
We further introduce the following quantities
\begin{equation}\label{eq:LIT}
 \begin{aligned}
 L(s)&:=\int_{\partial\Omega_s}b^pw_s\dA,\\
 I(s)&:=\int_{\partial\Omega_s}b^{p-1}\dA,\\
 \Tors(s)&:=N\int_{\Omega_s}\phi_s\dx.
 \end{aligned}
\end{equation}

For simplicity, at a fixed regular value $s$, we write
$\Omega=\Omega_s$, $\phi=\phi_s$ and $w=w_s$.
Let $B$ be as in Subsection~\ref{sec:torsion}. For any
$g\in C^\infty(\partial\Omega)$, we denote by $Z$ its
$B$-harmonic extension, namely the unique weak solution of
\[
 \begin{cases}
 -\Div(BDZ)=0 &\text{in }\Omega,\\
 Z=g &\text{on }\partial\Omega.
 \end{cases}
\]
By the uniform ellipticity of $B$, the maximum principle and
standard elliptic regularity, we have
$Z\in H^1(\Omega)\cap L^\infty(\Omega)$.
Moreover, $Z$ is smooth up to the boundary in a neighborhood
of $\partial\Omega$.

\begin{lemma}\label{lem:shape}
Let $Z$ be the $B$-harmonic extension of $\frac{w}{b}$.
Then, for any $h\in C^\infty(\RN)$, we have
\begin{equation}\label{eq:shape}
 \frac{d}{ds}\int_{\partial\Omega_s}hw_s\dA
 =-\int_{\partial\Omega}\frac{Nh+wD_{\nH}h}{b}\dA
 +\int_\Omega BDZ\cdot Dh\dx.
\end{equation}
Moreover,
\begin{equation}\label{eq:Tprime}
 -\Tors'(s)=\int_{\partial\Omega}\frac{w^2}{b}\dA.
\end{equation}
In particular, $L$ and $\Tors$ are locally Lipschitz continuous
on every interval of regular values of $v$.
\end{lemma}

\begin{proof}
Since $s$ is a regular value of $v$, there exists $\delta>0$
such that
\[
 |Dv|>0\quad\text{in }\{|v-s|\le 2\delta\}.
\]
Choose $X\in C_c^\infty(\RN,\RN)$ satisfying
\[
 X=-\frac{\nH}{b}\quad\text{in }\{|v-s|<\delta\},
 \qquad
 \supp X\subset\{|v-s|<2\delta\}.
\]
Let $T_t$ be the flow generated by $X$, that is,
\[
 \begin{cases}
 \frac{d}{dt}T_t(x)=X(T_t(x)),\\[1mm]
 T_0(x)=x.
 \end{cases}
\]
Since $Dv\cdot X=1$ in a neighborhood of $\partial\Omega$,
for sufficiently small $|t|$ we have
\[
 T_t(\Omega_s)=\Omega_{s+t},
 \qquad
 X\cdot\nu=-\frac{H(\nu)}{b}
 \quad\text{on }\partial\Omega.
\]

Set
\[
 \Phi_t:=\phi_{s+t}\circ T_t,\qquad
 J_t:=\det DT_t,\qquad
 \Gamma_t:=(DT_t)^{-\top},\qquad
 \zeta_t:=\Gamma_tD\Phi_t.
\]
By a change of variables, problem \eqref{eq:torsion} becomes
\[
 \begin{cases}
 -\Div C_t(x,D\Phi_t)=NJ_t &\text{in }\Omega,\\
 \Phi_t=0 &\text{on }\partial\Omega,
 \end{cases}
\]
where
\[
 C_t(x,\xi):=J_t(DT_t)^{-1}A(\Gamma_t\xi).
\]
In view of \eqref{eq:monotone}, for sufficiently small $|t|$
and $|\tau|$, there exist constants $c,C>0$ such that
\[
 \left\{
 \begin{aligned}
 \big(C_t(x,\xi)-C_t(x,\eta)\big)\cdot(\xi-\eta)
 &\ge c|\xi-\eta|^2,\\
 |C_t(x,\xi)-C_t(x,\eta)|
 &\le C|\xi-\eta|,\\
 |C_t(x,\xi)-C_\tau(x,\xi)|
 &\le C|t-\tau||\xi|,\\
 \|J_t-J_\tau\|_{L^\infty(\Omega)}
 &\le C|t-\tau|.
 \end{aligned}
 \right.
\]
Testing the equation with $\Phi_t$ yields a uniform bound
for $\|\Phi_t\|_{H_0^1(\Omega)}$. Subtracting the equations
satisfied by $\Phi_t$ and $\Phi_\tau$ and taking
$\Phi_t-\Phi_\tau$ as a test function, we obtain
\begin{align*}
 c\|D\Phi_t-D\Phi_\tau\|_{L^2(\Omega)}^2
 \le C|t-\tau|
 \big(1+\|D\Phi_\tau\|_{L^2(\Omega)}\big)\|D\Phi_t-D\Phi_\tau\|_{L^2(\Omega)}.
\end{align*}
Consequently,
\[
 \|\Phi_t-\Phi_\tau\|_{H_0^1(\Omega)}
 \le C|t-\tau|.
\]

For any $h\in C^\infty(\RN)$, set
\[
 \mathcal F_h(s):=\int_{\partial\Omega_s}hw_s\dA.
\]
By \eqref{eq:flux} and a change of variables, we have
\begin{align*}
 \mathcal F_h(s+t)
 &=\int_\Omega J_t
 \big[Nh(T_t)-A(\zeta_t)\cdot Dh(T_t)\big]\dx,\\
 \Tors(s+t)&=N\int_\Omega J_t\Phi_t\dx.
\end{align*}
It follows that $\mathcal F_h$ and $\Tors$ are locally
Lipschitz continuous. Choosing $h\in C^\infty(\RN)$ such
that $h=b^p$ in a neighborhood of $\partial\Omega$, we obtain
the local Lipschitz continuity of $L$.

We next compute the derivative of $\mathcal F_h$.
For any sequence $t\to0$, up to a subsequence,
\[
 \frac{\Phi_t-\phi}{t}\rightharpoonup\dot\Phi
 \quad\text{weakly in }H_0^1(\Omega).
\]
Define the shape derivative
\[
 \phi':=\dot\Phi-X\cdot D\phi\in H^1(\Omega).
\]
Since $\phi\in W^{2,2}(\Omega)$ and
$X\cdot D\phi=\frac{w}{b}$ on $\partial\Omega$, we have
\[
 \phi'=-\frac{w}{b}\quad\text{on }\partial\Omega.
\]
Moreover, using $\Gamma'_0=-(DX)^\top$, we deduce that
\[
 \frac{\zeta_t-D\phi}{t}
 \rightharpoonup
 D\dot\Phi-(DX)^\top D\phi
 =D\phi'+D^2\phi\,X
 \quad\text{weakly in }L^2(\Omega,\RN).
\]

Set
\[
 B_t:=\int_0^1
 DA\big(D\phi+\theta(\zeta_t-D\phi)\big)\,d\theta,
\]
where $DA(0)$ is understood as $\lambda_0\Id$ in the above
integral. By \eqref{eq:ell},
\[
 \lambda_0\Id\le B_t\le\Lambda_0\Id.
\]
Since $\zeta_t\to D\phi$ in $L^2(\Omega,\RN)$ and
$D\phi\ne0$ almost everywhere in $\Omega$, we have
$B_t\to B$ in measure. Hence, for any
$W\in L^2(\Omega,\RN)$,
\[
 B_tW\to BW\quad\text{strongly in }L^2(\Omega,\RN).
\]
Recalling that $DY=BD^2\phi$, we obtain
\begin{equation}\label{eq:diff}
 \frac{A(\zeta_t)-Y}{t}
 =B_t\frac{\zeta_t-D\phi}{t}
 \rightharpoonup BD\phi'+(DY)X
 \quad\text{weakly in }L^2(\Omega,\RN).
\end{equation}

Let $K=Nh-Y\cdot Dh$. By \eqref{eq:diff} and
$J'_0=\Div X$, along the chosen subsequence we obtain
\begin{equation}\label{eq:transport}
 \begin{aligned}
 \lim_{t\to0}\frac{\mathcal F_h(s+t)-\mathcal F_h(s)}{t}
 &=\int_\Omega
 \big(K\Div X+DK\cdot X-BD\phi'\cdot Dh\big)\dx\\
 &=\int_\Omega\Div(KX)\dx
 -\int_\Omega BD\phi'\cdot Dh\dx.
 \end{aligned}
\end{equation}
In particular, for any $h\in C_c^\infty(\Omega)$,
$\mathcal F_h(s+t)=0$ for sufficiently small $|t|$.
Therefore,
\[
 \int_\Omega BD\phi'\cdot Dh\dx=0
 \quad\text{for all }h\in C_c^\infty(\Omega).
\]
Together with the boundary condition for $\phi'$, this gives
\[
 \begin{cases}
 -\Div(BD\phi')=0 &\text{in }\Omega,\\[1mm]
 \phi'=-\frac{w}{b} &\text{on }\partial\Omega.
 \end{cases}
\]
By uniqueness, $\phi'=-Z$. In particular, the limit in
\eqref{eq:transport} is independent of the chosen subsequence.

Since $Y=-w\nH$ and $X\cdot\nu=-\frac{H(\nu)}{b}$
on $\partial\Omega$, it follows from \eqref{eq:transport} that
\begin{align*}
 \mathcal F_h'(s)
 &=\int_{\partial\Omega}
 (Nh-Y\cdot Dh)X\cdot\nu\dS
 +\int_\Omega BDZ\cdot Dh\dx\\
 &=-\int_{\partial\Omega}
 \frac{Nh+wD_{\nH}h}{b}\dA
 +\int_\Omega BDZ\cdot Dh\dx,
\end{align*}
which proves \eqref{eq:shape}.

Finally, differentiating $\Tors(s+t)$ at $t=0$, we obtain
\begin{align*}
 \Tors'(s)
 &=N\int_\Omega\big(\dot\Phi+\phi\Div X\big)\dx\\
 &=N\int_\Omega\big(\phi'+\Div(\phi X)\big)\dx\\
 &=-N\int_\Omega Z\dx.
\end{align*}
On the other hand, since $Y=BD\phi$ and $Z$ is $B$-harmonic,
\[
 \int_\Omega Y\cdot DZ\dx
 =\int_\Omega BDZ\cdot D\phi\dx=0.
\]
It follows from \eqref{eq:flux} that
\[
 -\Tors'(s)
 =N\int_\Omega Z\dx
 =\int_{\partial\Omega}wZ\dA
 =\int_{\partial\Omega}\frac{w^2}{b}\dA.
\]
This completes the proof.
\end{proof}

Combining Lemmas~\ref{lem:sqrt} and~\ref{lem:shape}, we establish
the following differential identity for $L(s)$, in which the
anisotropic mean curvature terms cancel.

\begin{proposition}\label{prop:identity}
Let $F$ and $Z$ be the $B$-harmonic extensions of $b^{p-1}$
and $\frac{w}{b}$, respectively. Then, for any regular value
$s\in(0,\max v)$, we have
\begin{equation}\label{eq:identity}
 \begin{aligned}
 &-L'(s)-\frac{p}{p-1}\int_{\partial\Omega}wf_v\dA+\frac{N-p}{p-1}I(s)\\
 &\qquad=\frac{p}{p-1}\int_\Omega Fm\dx
 +\frac{p}{(p-1)^2}\int_\Omega ZF^{\frac{2-p}{p-1}}BDF\cdot DF\dx
 \ge0,
 \end{aligned}
\end{equation}
where $m$ is defined in \eqref{eq:m}.
\end{proposition}

\begin{proof}
Choosing $h\in C^\infty(\RN)$ such that $h=b^p$ in a
neighborhood of $\partial\Omega$, it follows from
\eqref{eq:shape} and \eqref{eq:curvature} that
\begin{equation}\label{eq:Lprime}
 \begin{aligned}
 -L'(s)
 &=NI(s)+p\int_{\partial\Omega}
 wb^{p-2}D_{\nH}b\dA
 -\int_\Omega BDZ\cdot Dh\dx\\
 &=NI(s)+\frac{p}{p-1}\int_{\partial\Omega}
 w\big(f_v-S_Hb^{p-1}\big)\dA
 -\int_\Omega BDZ\cdot Dh\dx.
 \end{aligned}
\end{equation}

By the maximum principle, there exist constants $c,C>0$
such that
\[
 0<c\le F\le C,\qquad 0\le Z\le C
 \quad\text{in }\Omega.
\]
By the boundary values of $F$ and $Z$, we have
\[
 \begin{cases}
 F^{\frac{p}{p-1}}=b^p=h &\text{on }\partial\Omega,\\[1mm]
 ZF^{\frac{1}{p-1}}=\frac{w}{b}b=w=G
 &\text{on }\partial\Omega.
 \end{cases}
\]
Consequently,
\[
 h-F^{\frac{p}{p-1}}\in H_0^1(\Omega),\qquad
 ZF^{\frac{1}{p-1}}-G\in H_0^1(\Omega).
\]
Using the $B$-harmonicity of $Z$ and $F$, respectively,
we obtain
\begin{align*}
 \int_\Omega BDZ\cdot Dh\dx
 &=\int_\Omega BDZ\cdot D(F^{\frac{p}{p-1}})\dx\\
 &=\frac{p}{p-1}\int_\Omega F^{\frac{1}{p-1}}BDZ\cdot DF\dx\\
 &=\frac{p}{p-1}\int_\Omega BDF\cdot D(ZF^{\frac{1}{p-1}})\dx\\
 &\quad-\frac{p}{(p-1)^2}\int_\Omega ZF^{\frac{2-p}{p-1}}BDF\cdot DF\dx\\
 &=\frac{p}{p-1}\int_\Omega BDG\cdot DF\dx\\
 &\quad-\frac{p}{(p-1)^2}\int_\Omega ZF^{\frac{2-p}{p-1}}BDF\cdot DF\dx.
\end{align*}
On the other hand, by \eqref{eq:green},
\begin{align*}
 \int_\Omega BDG\cdot DF\dx
 &=\int_{\partial\Omega}(N-1-S_Hw)b^{p-1}\dA
 -\int_\Omega Fm\dx\\
 &=(N-1)I(s)-\int_{\partial\Omega}S_Hwb^{p-1}\dA
 -\int_\Omega Fm\dx.
\end{align*}
Substituting the above identities into \eqref{eq:Lprime}
and cancelling the curvature terms, we deduce that
\begin{align*}
 -L'(s)
 &=\left(N-\frac{p}{p-1}(N-1)\right)I(s)
 +\frac{p}{p-1}\int_{\partial\Omega}wf_v\dA\\
 &\quad+\frac{p}{p-1}\int_\Omega Fm\dx
 +\frac{p}{(p-1)^2}\int_\Omega ZF^{\frac{2-p}{p-1}}BDF\cdot DF\dx.
\end{align*}
Since
\[
 N-\frac{p}{p-1}(N-1)=-\frac{N-p}{p-1},
\]
the desired conclusion follows from $m\ge0$ and the uniform
ellipticity of $B$.
\end{proof}

We now extend the differential inequality in
Proposition~\ref{prop:identity} across critical values of $v$.
For $0<\alpha<\beta<\max v$, we denote
\[
 D_{\alpha,\beta}(v):=\{x\in\RN:\alpha<v(x)<\beta\}.
\]

\begin{proposition}\label{prop:integrated}
Let $\alpha$ and $\beta$ be two regular values of $v$ satisfying
$0<\alpha<\beta<\max v$. Assume that all critical points of $v$
in $\{\alpha\le v\le\beta\}$ are nondegenerate. Then
\begin{equation}\label{eq:integrated}
 \frac{p}{p-1}\int_\alpha^\beta\int_{\partial\Omega_s}f_vw_s\dA\ds
 \le L(\alpha)-L(\beta)
 +\frac{N-p}{p-1}\int_{D_{\alpha,\beta}(v)}b^p\dx.
\end{equation}
Moreover, for any $e\in C(D_{\alpha,\beta}(v)\cap\{Dv\ne0\})$
such that $be\in L^2(D_{\alpha,\beta}(v))$, we have
\begin{equation}\label{eq:error}
 \int_\alpha^\beta\int_{\partial\Omega_s}|e|w_s\dA\ds
 \le\Tors(\alpha)^{\frac{1}{2}}
 \|be\|_{L^2(D_{\alpha,\beta}(v))}.
\end{equation}
Here and in what follows, the boundary integrals are evaluated
at regular values of $v$.
\end{proposition}

\begin{proof}
By the nondegeneracy assumption and the compactness of
$\{\alpha\le v\le\beta\}$, there are only finitely many critical
points in this set. In particular,
\[
 |\{x\in\RN:v(x)=s\}|=0
 \quad\text{for all }s\in[\alpha,\beta].
\]
Let $D$ be a ball such that $\overline{\Omega_\alpha}\subset D$.
For every $s\in[\alpha,\beta]$, let $\phi_s\in H_0^1(\Omega_s)$
be the unique variational solution of \eqref{eq:torsion},
extended by zero outside $\Omega_s$.

We first claim that
\[
 s\longmapsto\phi_s\in C([\alpha,\beta],H_0^1(D)).
\]
Indeed, let $s_j\to s$. Testing \eqref{eq:torsion} with
$\phi_{s_j}$ and applying Poincar\'e's inequality and the
comparison principle, we obtain
\[
 \|\phi_{s_j}\|_{H_0^1(D)}
 +\|\phi_{s_j}\|_{L^\infty(D)}\le C,
\]
where $C>0$ is independent of $j$. Hence, up to a subsequence,
there exists $\phi_*\in H_0^1(D)\cap L^\infty(D)$ such that
\[
 \begin{cases}
 \phi_{s_j}\rightharpoonup\phi_*
 &\text{weakly in }H_0^1(D),\\
 \phi_{s_j}\to\phi_*
 &\text{strongly in }L^2(D),\\
 \phi_{s_j}\to\phi_*
 &\text{a.e. in }D.
 \end{cases}
\]

Since every compact subset of $\{v<s\}$ is disjoint from
$\Omega_{s_j}$ for sufficiently large $j$, we have
$\phi_*=0$ almost everywhere in $\{v<s\}$. Consequently,
$\phi_*$ has zero trace on the regular part of
$\partial\Omega_s$.

Set
\[
 \Sigma_s:=\{x\in\RN:v(x)=s,\ Dv(x)=0\}.
\]
Since $\Sigma_s$ is finite, it has zero $2$-capacity.
Thus there exists a family of cutoff functions $\chi_\eps$
satisfying
\[
 \begin{cases}
 0\le\chi_\eps\le1,\\
 \chi_\eps=0 &\text{in a neighborhood of }\Sigma_s,\\
 \chi_\eps=1
 &\text{in }D\setminus\displaystyle\bigcup_{x\in\Sigma_s}
 B_\eps(x),\\
 \|D\chi_\eps\|_{L^2(D)}\to0
 &\text{as }\eps\to0^+.
 \end{cases}
\]
Here one may choose standard radial cutoff functions for $N>2$
and logarithmic cutoff functions for $N=2$.
By the trace theorem,
$\chi_\eps\phi_*\in H_0^1(\Omega_s)$. Moreover,
\begin{align*}
 \|D((1-\chi_\eps)\phi_*)\|_{L^2(D)}
 \le\|\phi_*\|_{L^\infty(D)}
 \|D\chi_\eps\|_{L^2(D)}+\|(1-\chi_\eps)D\phi_*\|_{L^2(D)}
 \longrightarrow0.
\end{align*}
Therefore, $\phi_*\in H_0^1(\Omega_s)$.

For any $\zeta\in C_c^\infty(\Omega_s)$, we have
$\supp\zeta\subset\Omega_{s_j}$ for sufficiently large $j$.
It follows from \eqref{eq:monotone} and \eqref{eq:torsion}
that
\begin{align*}
 \lambda_0\int_D|D\phi_{s_j}-D\zeta|^2\dx
 &\le\int_D\big(A(D\phi_{s_j})-A(D\zeta)\big)
 \cdot D(\phi_{s_j}-\zeta)\dx\\
 &=N\int_D(\phi_{s_j}-\zeta)\dx-\int_D A(D\zeta)\cdot D(\phi_{s_j}-\zeta)\dx.
\end{align*}
Passing to the upper limit as $j\to\infty$, we obtain
\begin{align*}
 \lambda_0\limsup_{j\to\infty}
 \int_D|D\phi_{s_j}-D\zeta|^2\dx
 \le N\int_D(\phi_*-\zeta)\dx-\int_D A(D\zeta)\cdot D(\phi_*-\zeta)\dx.
\end{align*}
By the density of $C_c^\infty(\Omega_s)$ in $H_0^1(\Omega_s)$,
letting $\zeta\to\phi_*$ strongly in $H_0^1(\Omega_s)$ yields
\[
 \phi_{s_j}\to\phi_*
 \quad\text{strongly in }H_0^1(D).
\]
Passing to the limit in the weak formulation of
\eqref{eq:torsion}, we deduce that
\[
 \int_{\Omega_s}A(D\phi_*)\cdot D\eta\dx
 =N\int_{\Omega_s}\eta\dx
 \quad\text{for all }\eta\in H_0^1(\Omega_s).
\]
By uniqueness, $\phi_*=\phi_s$, which proves the claim.

Consequently, $\Tors\in C([\alpha,\beta])$. Moreover,
since $b^p\in C^1(\RN)$, it follows from \eqref{eq:flux} that
\[
 L(s)=\int_{\Omega_s}
 \big(Nb^p-A(D\phi_s)\cdot D(b^p)\big)\dx.
\]
The above representation and the strong continuity of
$\phi_s$ in $H_0^1(D)$ imply that $L$ admits a continuous
extension to $[\alpha,\beta]$.

Let $s_1<\cdots<s_k$ be all the critical values of $v$
in $(\alpha,\beta)$ and set $s_0=\alpha$, $s_{k+1}=\beta$.
Integrating \eqref{eq:Tprime} over each interval
$(s_i,s_{i+1})$ and using the continuity of $\Tors$ and
the monotone convergence theorem, we obtain
\begin{equation}\label{eq:torsiondiff}
 \begin{aligned}
 \int_\alpha^\beta\int_{\partial\Omega_s}
 \frac{w_s^2}{b}\dA\ds
 =\sum_{i=0}^{k}
 \big(\Tors(s_i)-\Tors(s_{i+1})\big)=\Tors(\alpha)-\Tors(\beta).
 \end{aligned}
\end{equation}

By Lemma~\ref{lem:shape} and \eqref{eq:flux}, the measures
$w_s\,dA_H$ depend weakly continuously on $s$ on each interval
of regular values. By uniform approximation on compact regular
bands, the map
\[
 s\longmapsto\int_{\partial\Omega_s}|e|w_s\dA
\]
is continuous on each such interval and hence measurable
on $(\alpha,\beta)$.

Since $b=|Dv|H(\nu)$, the coarea formula yields
\[
 \int_\alpha^\beta\int_{\partial\Omega_s}
 b|e|^2\dA\ds
 =\int_{D_{\alpha,\beta}(v)}b^2|e|^2\dx.
\]
Combining the Cauchy--Schwarz inequality with
\eqref{eq:torsiondiff}, we deduce that
\begin{align*}
 \int_\alpha^\beta\int_{\partial\Omega_s}|e|w_s\dA\ds
 &\le\left(
 \int_\alpha^\beta\int_{\partial\Omega_s}
 \frac{w_s^2}{b}\dA\ds
 \right)^{\frac{1}{2}}\left(
 \int_\alpha^\beta\int_{\partial\Omega_s}
 b|e|^2\dA\ds
 \right)^{\frac{1}{2}}\\
 &=\big(\Tors(\alpha)-\Tors(\beta)\big)^{\frac{1}{2}}
 \|be\|_{L^2(D_{\alpha,\beta}(v))}\\
 &\le\Tors(\alpha)^{\frac{1}{2}}
 \|be\|_{L^2(D_{\alpha,\beta}(v))},
\end{align*}
which proves \eqref{eq:error}.

Finally, by the homogeneity of $A_p$, we have
\[
 |DA_p(\xi)|\le C|\xi|^{p-2}
 \quad\text{for }\xi\ne0.
\]
Consequently,
\[
 b|f_v|\le C|Dv|^{p-1}|D^2v|
 \quad\text{in }\{Dv\ne0\}.
\]
In particular, $bf_v\in L^2(D_{\alpha,\beta}(v))$ for every
$1<p<N$. Applying \eqref{eq:error} with $e=f_v$, we obtain
\[
 \int_\alpha^\beta\int_{\partial\Omega_s}
 |f_v|w_s\dA\ds<\infty.
\]
Moreover, by the coarea formula,
\[
 \int_\alpha^\beta I(s)\ds
 =\int_\alpha^\beta\int_{\partial\Omega_s}
 b^{p-1}\dA\ds
 =\int_{D_{\alpha,\beta}(v)}b^p\dx.
\]
Integrating \eqref{eq:identity} over each interval of regular
values and using the continuity of $L$, we conclude that
\begin{align*}
 \frac{p}{p-1}\int_\alpha^\beta\int_{\partial\Omega_s}f_vw_s\dA\ds
 &\le\sum_{i=0}^{k}\big(L(s_i)-L(s_{i+1})\big)
 +\frac{N-p}{p-1}\int_\alpha^\beta I(s)\ds\\
 &=L(\alpha)-L(\beta)
 +\frac{N-p}{p-1}\int_{D_{\alpha,\beta}(v)}b^p\dx.
\end{align*}
This completes the proof.
\end{proof}

\begin{remark}\label{rem:velocity}
The preceding inequality admits a geometric interpretation
in terms of the volume-preserving variation introduced in
\eqref{eq:speed}. Indeed, for any continuous function $g$,
\[
 \begin{aligned}
 \int_{\partial\Omega_s}g(s)V_\nu\dS&=0,\\
 \int_{\partial\Omega_s}\frac{V_\nu}{r^p}\dS
 &=\Gap_H(\Omega_s)
 \quad\text{if }0\in\Omega_s.
 \end{aligned}
\]
Assume that $[\alpha,\beta]$ consists entirely of regular
values of $v$ and set
\[
 M(s):=\int_{\partial\Omega_s}b^px\cdot\nu\dS.
\]
A direct computation gives the following Pohozaev-type identity
\[
 \Div\left((x\cdot Dv)A_p(Dv)-\frac{b^p}{p}x\right)
 =-f_v\,x\cdot Dv-\frac{N-p}{p}b^p.
\]
Since
\[
 \left((x\cdot Dv)A_p(Dv)-\frac{b^p}{p}x\right)\cdot\nu
 =\frac{p-1}{p}b^px\cdot\nu
 \quad\text{on }\partial\Omega_s,
\]
the divergence theorem yields
\[
 \int_{D_{\alpha,\beta}(v)}f_v\,x\cdot Dv\dx
 =\frac{p-1}{p}\big(M(\beta)-M(\alpha)\big)
 -\frac{N-p}{p}\int_{D_{\alpha,\beta}(v)}b^p\dx.
\]
Combining \eqref{eq:speed}, \eqref{eq:integrated} and the
coarea formula, we obtain
\begin{align*}
 \int_\alpha^\beta\int_{\partial\Omega_s}f_vV_\nu\dS\ds
 &=\int_\alpha^\beta\int_{\partial\Omega_s}f_vw_s\dA\ds
 +\int_{D_{\alpha,\beta}(v)}f_v\,x\cdot Dv\dx\\
 &\le\frac{p-1}{p}\big((L-M)(\alpha)-(L-M)(\beta)\big).
\end{align*}
This inequality motivates the choice of the vector field $V$.
For weak solutions, we shall apply \eqref{eq:integrated}
directly, thereby avoiding the construction of a continuous
deformation of the superlevel sets.
\end{remark}

\subsection{Interior regularity and weighted approximation}\label{sec:approx}

In what follows, we assume that $H\in C^2(\RN\setminus\{0\})$
satisfies \eqref{eq:ell} and that $u\in\Dsp$ is a positive weak
solution of \eqref{eq:main}. For simplicity, we denote
\[
 \mathcal O:=\RN\setminus\{0\},\qquad
 f:=\frac{\gamma}{r^p}u^{p-1}+u^{p^*-1},\qquad
 \sigma:=A_p(Du).
\]
We first establish the following interior regularity result,
which will be used in the subsequent approximation argument.

\begin{lemma}\label{lem:reg}
There exists $\delta\in(0,1)$ such that
\[
 u\in C_{\loc}^{1,\delta}(\mathcal O),\qquad
 \sigma\in W_{\loc}^{1,2}(\mathcal O,\RN).
\]
Moreover, denoting the critical set of $u$ by
\[
 \mathcal Z_u:=\{x\in\mathcal O:Du(x)=0\},
\]
we have
\[
 |\mathcal Z_u|=0,\qquad
 u\in W_{\loc}^{2,2}(\mathcal O\setminus\mathcal Z_u).
\]
\end{lemma}

\begin{proof}
Set
\[
 W:=\frac{\gamma}{r^p}+u^{p^*-p}.
\]
Since $u\in L^{p^*}(\RN)$ and
$(p^*-p)\frac{N}{p}=p^*$, we have
\[
 W\in L_{\loc}^{\frac{N}{p}}(\mathcal O).
\]
We first claim that
\[
 u\in L_{\loc}^{\ell}(\mathcal O)
 \quad\text{for all }1\le\ell<\infty.
\]

For any $t\ge1$ and $m>0$, let
\[
 u_m:=\min\{u,m\},\qquad z_m:=u u_m^{t-1}.
\]
Taking $\eta^p u u_m^{p(t-1)}$ as a test function in
\eqref{eq:weak}, where $0\le\eta\in C_c^\infty(\mathcal O)$,
and applying Young's inequality, we obtain
\[
 \int_{\mathcal O}\eta^pu_m^{p(t-1)}|Du|^p\dx
 \le C\left(
 \int_{\mathcal O}|D\eta|^pz_m^p\dx
 +\int_{\mathcal O}W(\eta z_m)^p\dx
 \right).
\]
Since
\[
 |Dz_m|\le t u_m^{t-1}|Du|,
\]
the Sobolev inequality yields
\begin{equation}\label{eq:iteration}
 \|\eta z_m\|_{L^{p^*}(\mathcal O)}^p
 \le C_t\left(
 \int_{\mathcal O}|D\eta|^pz_m^p\dx
 +\int_{\mathcal O}W(\eta z_m)^p\dx
 \right),
\end{equation}
where $C_t>0$ is independent of $m$.

For any $K>0$, set $E_K:=\supp\eta\cap\{W>K\}$.
By H\"older's inequality,
\begin{align*}
 \int_{\mathcal O}W(\eta z_m)^p\dx
 &\le K\int_{\mathcal O}(\eta z_m)^p\dx
 +\int_{E_K}W(\eta z_m)^p\dx\\
 &\le K\int_{\mathcal O}(\eta z_m)^p\dx
 +\|W\|_{L^{\frac{N}{p}}(E_K)}
 \|\eta z_m\|_{L^{p^*}(\mathcal O)}^p.
\end{align*}
Choosing $K>0$ sufficiently large such that
\[
 C_t\|W\|_{L^{\frac{N}{p}}(E_K)}\le\frac{1}{2},
\]
we deduce from \eqref{eq:iteration} that
\[
 \|\eta z_m\|_{L^{p^*}(\mathcal O)}^p
 \le 2C_t\int_{\mathcal O}
 \big(|D\eta|^p+K\eta^p\big)u^{pt}\dx.
\]
Letting $m\to\infty$ and applying Fatou's lemma, we obtain
\[
 u\in L_{\loc}^{pt}(\mathcal O)
 \quad\Longrightarrow\quad
 u\in L_{\loc}^{p^*t}(\mathcal O).
\]
Taking $t_k=\left(\frac{p^*}{p}\right)^k$, $k\ge0$,
the claim follows by iteration.

Consequently,
\[
 f=\frac{\gamma}{r^p}u^{p-1}+u^{p^*-1}
 \in L_{\loc}^{\ell}(\mathcal O)
 \quad\text{for all }1\le\ell<\infty.
\]
By the interior regularity results of Antonini, Ciraolo and
Farina \cite{ACF}, there exists $\delta\in(0,1)$ such that
\[
 u\in C_{\loc}^{1,\delta}(\mathcal O),\qquad
 \sigma\in W_{\loc}^{1,2}(\mathcal O,\RN).
\]

Furthermore, by the Stampacchia theorem,
\[
 D\sigma=0\quad\text{a.e. on }
 \{\sigma=0\}=\mathcal Z_u.
\]
On the other hand, it follows from \eqref{eq:main} that
\[
 -\Div\sigma=f>0\quad\text{a.e. in }\mathcal O,
\]
which implies that $|\mathcal Z_u|=0$.

Finally, since $A_p^{-1}$ is locally Lipschitz continuous
in $\RN\setminus\{0\}$, the identity
\[
 Du=A_p^{-1}(\sigma)
\]
and the Sobolev chain rule yield
\[
 u\in W_{\loc}^{2,2}(\mathcal O\setminus\mathcal Z_u).
\]
This completes the proof.
\end{proof}

We next construct a smooth approximation of the norm $H$.
Let $\{\kappa_j\}$ be a sequence of nonnegative smooth approximate
identities on $\mathrm{SO}(N)$ and define
\begin{equation}\label{eq:smoothing}
 H_j(\xi):=\left(
 \int_{\mathrm{SO}(N)}H^2(R\xi)\kappa_j(R)\,dR
 \right)^{\frac{1}{2}},
\end{equation}
where $dR$ denotes the normalized Haar measure on $\mathrm{SO}(N)$.
By Minkowski's inequality and the properties of approximate
identities, $H_j$ is an even norm satisfying
\[
 H_j\in C^\infty(\RN\setminus\{0\}),\qquad
 H_j\to H\quad\text{in }C^2(\mathbb S^{N-1}).
\]
Moreover, differentiating \eqref{eq:smoothing} and using
\eqref{eq:ell}, we obtain
\[
 \lambda_0\Id\le D^2\left(\frac{H_j^2}{2}\right)(\xi)
 \le\Lambda_0\Id
 \quad\text{for all }\xi\ne0,
\]
with $\lambda_0$ and $\Lambda_0$ independent of $j$.

Set
\[
 r_j:=H_j^\circ,\qquad
 \rho_j:=\frac{r_j^2}{2},\qquad
 A_{k,j}:=D\left(\frac{H_j^k}{k}\right).
\]
Since $D\rho_j=A_{2,j}^{-1}$, it follows from
\eqref{eq:monotone} that
\[
 |D\rho_j(x)-D\rho(x)|
 \le\frac{1}{\lambda_0}
 |A_{2,j}(D\rho(x))-A_2(D\rho(x))|.
\]
Consequently,
\begin{equation}\label{eq:dualconv}
 \rho_j\to\rho\quad\text{in }C_{\loc}^1(\RN),
 \qquad
 \frac{1}{C}|x|\le r_j(x)\le C|x|,
\end{equation}
where $C>0$ is independent of $j$.

\begin{lemma}\label{lem:approx}
Let $K\subset\mathcal O$ be a compact annulus. Then there exists
a sequence $\{v_j\}$ of smooth functions defined in a neighborhood
of $K$, having only nondegenerate critical points, such that
\[
 v_j\to u\quad\text{in }C^1(K).
\]
Moreover, setting $b_j:=H_j(Dv_j)$ and
\[
 f_j:=
 \begin{cases}
 -\Div A_{p,j}(Dv_j) &\text{if }Dv_j\ne0,\\
 0 &\text{if }Dv_j=0,
 \end{cases}
\]
we have
\begin{equation}\label{eq:residual}
 \|b_j(f_j-f)\|_{L^2(K)}\longrightarrow0
 \quad\text{as }j\to\infty.
\end{equation}
\end{lemma}

\begin{proof}
Let $U$ be an open annulus such that
$K\Subset U\Subset\mathcal O$, and let $\eta_\eps$ be a
standard mollifier supported in $B_\eps(0)$.
For $\eps=\eps_j\to0^+$, define
\[
 v_j(x):=(u*\eta_\eps)(x)+d_j\cdot x,
 \qquad |d_j|^{p-1}\le\eps^2.
\]
By Sard's theorem, we may choose $d_j\in\RN$ such that $-d_j$
is a regular value of $D(u*\eta_\eps)$ in $U$.
Consequently, all critical points of $v_j$ in $U$ are
nondegenerate. Moreover, by Lemma~\ref{lem:reg},
\[
 v_j\to u\quad\text{in }C^1(K).
\]

We next establish a pointwise estimate for $A_p$.
By direct computation,
\[
 DA_p(\xi)=H^{p-2}(\xi)
 \left(H(\xi)D^2H(\xi)
 +(p-1)DH(\xi)\otimes DH(\xi)\right).
\]
Since $H$ is convex, it follows from \eqref{eq:ell} that
\begin{equation}\label{eq:comparability}
 c|\xi|^{p-2}\Id\le DA_p(\xi)
 \le C|\xi|^{p-2}\Id
 \quad\text{for all }\xi\ne0.
\end{equation}
Hence, for any $\xi,z\in\RN$ with $|\xi|+|z|>0$,
\begin{align*}
 &(A_p(\xi)-A_p(z))\cdot(\xi-z)\\
 &\quad=\int_0^1
 DA_p(z+t(\xi-z))(\xi-z)\cdot(\xi-z)\,dt\\
 &\quad\ge c|\xi-z|^2
 \int_0^1|z+t(\xi-z)|^{p-2}\,dt\\
 &\quad\ge c(|\xi|+|z|)^{p-2}|\xi-z|^2.
\end{align*}
Here the singularity at the origin is integrable for $1<p<2$.
Consequently,
\[
 |A_p(\xi)-A_p(z)|
 \ge c(|\xi|+|z|)^{p-2}|\xi-z|.
\]
In particular, on every bounded subset of $\RN$, we have
\begin{equation}\label{eq:pointstress}
 |z|^{p-1}|\xi-z|+|\xi-z|^p
 \le C|A_p(\xi)-A_p(z)|.
\end{equation}

For $x\in K$, let $B=B_\eps(x)\subset U$ and denote
\[
 \langle h\rangle_B:=\frac{1}{|B|}\int_B h\dx.
\]
Set
\[
 g:=Du,\qquad
 z:=A_p^{-1}(\langle\sigma\rangle_B),\qquad
 J:=\langle|g-z|\rangle_B.
\]
The strict convexity and coercivity of $\frac{H^p}{p}$ ensure
the existence of $A_p^{-1}$. Moreover, $z$ and $J$ are uniformly
bounded by Lemma~\ref{lem:reg}.

By \eqref{eq:pointstress}, Jensen's inequality and
Poincar\'e's inequality, we obtain
\begin{align*}
 |z|^{p-1}J+J^p
 &\le\left\langle
 |z|^{p-1}|g-z|+|g-z|^p
 \right\rangle_B\\
 &\le C\left\langle
 |A_p(g)-A_p(z)|
 \right\rangle_B\\
 &=C\left\langle
 |\sigma-\langle\sigma\rangle_B|
 \right\rangle_B\\
 &\le C\eps\langle|D\sigma|\rangle_B.
\end{align*}
On the other hand, since $\int_{\RN}D\eta_\eps\dx=0$,
we have
 $$|Dv_j(x)-z|
 \le\int_B|g(y)-z|\eta_\eps(x-y)\,dy+|d_j|\le CJ+|d_j|,$$
and
$$|D^2v_j(x)|
 \le\int_B|g(y)-z||D\eta_\eps(x-y)|\,dy\le\frac{C}{\eps}J.$$

Combining the above estimates with $|d_j|^{p-1}\le\eps^2$,
we deduce that
\begin{equation}\label{eq:maximal}
 \begin{aligned}
 |Dv_j|^{p-1}|D^2v_j|
 &\le\frac{C}{\eps}
 \big(|z|^{p-1}J+J^p+|d_j|^{p-1}J\big)\\
 &\le C\langle|D\sigma|\rangle_B+C\eps.
 \end{aligned}
\end{equation}

Since \eqref{eq:comparability} holds uniformly for $A_{p,j}$,
it follows from \eqref{eq:maximal} that
\begin{align*}
 |b_jf_j|
 &\le C|Dv_j|^{p-1}|D^2v_j|\\
 &\le C\langle|D\sigma|\rangle_B+C\eps\\
 &\le C\big(\mathcal M(|D\sigma|\mathbf{1}_U)+1\big),
\end{align*}
where $\mathcal M$ denotes the Hardy--Littlewood maximal
operator. By Lemma~\ref{lem:reg} and the Hardy--Littlewood
maximal theorem,
\[
 \|\mathcal M(|D\sigma|\mathbf{1}_U)\|_{L^2(\RN)}
 \le C\|D\sigma\|_{L^2(U)}<\infty.
\]

Finally, by Lemma~\ref{lem:reg},
\[
 u\in W_{\loc}^{2,2}(\mathcal O\setminus\mathcal Z_u),
 \qquad |\mathcal Z_u|=0.
\]
Thus
\[
 D^2v_j\to D^2u
 \quad\text{a.e. in }K\setminus\mathcal Z_u.
\]
Together with the convergence of $H_j$ to $H$ in
$C_{\loc}^2(\RN\setminus\{0\})$, this implies that
\begin{align*}
 f_j
 =-\tr\big(DA_{p,j}(Dv_j)D^2v_j\big)\longrightarrow-\tr\big(DA_p(Du)D^2u\big)
 =f\quad\text{a.e. in }K.
\end{align*}
Since $\{b_j\}$ is uniformly bounded in $K$ and
$f\in L^\infty(K)$, we have
\[
 |b_j(f_j-f)|
 \le C\big(\mathcal M(|D\sigma|\mathbf{1}_U)+1\big)
 \in L^2(K).
\]
The dominated convergence theorem yields
\[
 \lim_{j\to\infty}\int_K b_j^2|f_j-f|^2\dx=0,
\]
which proves \eqref{eq:residual}.
\end{proof}

\section{Proof of the main theorem}\label{sec:proof}

In this section, we prove Theorem~\ref{thm:main} and
Corollary~\ref{cor:extremal}. Combining the asymptotic estimates
in Theorem~\ref{thm:ends} with the approximation argument in
Lemma~\ref{lem:approx}, we apply Propositions~\ref{prop:hardy}
and~\ref{prop:integrated} to establish an integral inequality
for the superlevel sets of the solution. Exploiting the double
criticality of \eqref{eq:main} and testing against divergence-free
vector fields, we establish the anisotropic radial symmetry of
positive finite-energy solutions. Finally, by the Emden--Fowler
transformation and a Hamiltonian argument, we prove the strict
radial monotonicity and uniqueness of solutions up to dilation.

\begin{proof}[Proof of Theorem~\ref{thm:main}]
Let $u\in\Dsp$ be a positive weak solution of \eqref{eq:main}.
We divide the proof into four steps.

\medskip
\noindent\textbf{Step 1. Localization and approximation.}\par\nobreak

By Lemma~\ref{lem:reg} and \eqref{eq:asymp}, we have
\[
 u\in C_{\loc}^{1,\delta_0}(\mathcal O),\qquad
 \lim_{r(x)\to0}u(x)=+\infty,\qquad
 \lim_{r(x)\to\infty}u(x)=0.
\]
The lower bounds in \eqref{eq:asymp} and the comparison
principle on annuli imply that $u>0$ in $\mathcal O$.
Set $u(0)=+\infty$ and $E_s:=\{u>s\}$. Since $Du=0$ almost
everywhere on each level set, Lemma~\ref{lem:reg} yields
\[
 |\{u=s\}|=0\qquad\text{for every }s>0.
\]

Fix $0<\alpha<\beta<\infty$. Choose $0<4\delta<R$ such that
\[
 \begin{cases}
 u>2\beta &\text{in }B_{2\delta},\\[1mm]
 u<\frac{\alpha}{2}
 &\text{in }\RN\setminus B_{\frac{R}{2}}.
 \end{cases}
\]
Let $\widetilde v_j$ be the approximations given by
Lemma~\ref{lem:approx} on the compact annulus
\[
 K:=\{x\in\RN:\delta\le |x|\le R\}.
\]
By adding constants tending to zero, we may assume that
$\alpha$ and $\beta$ are regular values of $\widetilde v_j$
on $K$.

Choose two cutoff functions $0\le\chi,\psi\le1$ satisfying
\[
 \begin{cases}
 \chi\in C_c^\infty(B_{2\delta}),
 &\chi=1\quad\text{on }B_\delta,\\[1mm]
 \psi\in C_c^\infty(B_R),
 &\psi=1\quad\text{on }B_{\frac{R}{2}}.
 \end{cases}
\]
Define
\[
 v_j:=3\beta\chi+(1-\chi)\psi\widetilde v_j,
\]
where the second term is extended by zero outside $K$.
For sufficiently large $j$, we have
$v_j\in C_c^\infty(\RN)$ and
\[
 \{\alpha\le v_j\le\beta\}
 \subset\left\{2\delta\le|x|\le\frac{R}{2}\right\},
\]
where $v_j=\widetilde v_j$. Consequently,
Proposition~\ref{prop:integrated} applies to $v_j$
with the norm $H_j$.

For simplicity, we denote
\[
 \begin{aligned}
 E_{j,s}&:=\{v_j>s\},&
 D_j&:=\{\alpha<v_j<\beta\},\\
 V_j&:=\frac{1}{r_j^p},&
 \Gap_j(s)&:=\Gap_{H_j}(E_{j,s}).
 \end{aligned}
\]
At critical values of $v_j$, we set $\Gap_j(s)=0$.
In what follows, the subscript $j$ indicates the corresponding
quantities associated with $v_j$ and $H_j$.

Since
\[
 B_\delta\subset E_{j,s}\subset B_R
 \quad\text{for all }s\in[\alpha,\beta],
\]
it follows from \eqref{eq:ball} and \eqref{eq:dualconv} that
\[
 \sup_j\Tors_j(\alpha)<\infty.
\]

\medskip
\noindent\textbf{Step 2. Cancellation of the volume terms.}\par\nobreak

Set
\[
 e_j:=f_j-\gamma V_jv_j^{p-1}-v_j^{p^*-1}
 \quad\text{in }D_j.
\]
By \eqref{eq:dualconv}, \eqref{eq:residual} and the $C^1$
convergence of $\widetilde v_j$ to $u$ on $K$, we obtain
\[
 \|b_je_j\|_{L^2(D_j)}\longrightarrow0.
\]
Hence, by \eqref{eq:error},
\[
 \int_\alpha^\beta\int_{\partial E_{j,s}}
 |e_j|w_{j,s}\,dA_{H_j}\ds
 \le\Tors_j(\alpha)^{\frac{1}{2}}
 \|b_je_j\|_{L^2(D_j)}
 =o_j(1).
\]
Moreover, by \eqref{eq:flux} and the definition of $\Gap_j$,
$$ \int_{\partial E_{j,s}}w_{j,s}\,dA_{H_j}
 =N|E_{j,s}|,$$
 and
$$ \int_{\partial E_{j,s}}V_jw_{j,s}\,dA_{H_j}
 =(N-p)\int_{E_{j,s}}V_j\dx+\Gap_j(s).$$

Substituting the above identities into \eqref{eq:integrated}
and using $L_j(\beta)\ge0$, we deduce that
\begin{equation}\label{eq:bulk}
 \frac{p\gamma}{p-1}\int_\alpha^\beta s^{p-1}\Gap_j(s)\ds
 \le L_j(\alpha)+\frac{N-p}{p-1}\int_{D_j}b_j^p\dx
 -\frac{p}{p-1}\mathcal B_j+o_j(1),
\end{equation}
where
\[
 \mathcal B_j:=\int_\alpha^\beta\left(
 Ns^{p^*-1}|E_{j,s}|
 +\gamma(N-p)s^{p-1}\int_{E_{j,s}}V_j\dx
 \right)\ds.
\]

For fixed $\alpha,\beta$, the sets $E_{j,s}$ and $E_s$
coincide outside the unmodified annulus for every
$s\in[\alpha,\beta]$. Since each positive level set of $u$
has zero measure and
\[
 V_j(x)\le\frac{C}{|x|^p},
\]
the dominated convergence theorem yields
$$ \int_{D_j}b_j^p\dx
 \longrightarrow
 \int_{\{\alpha<u<\beta\}}H^p(Du)\dx
 \le\En:=\int_{\RN}H^p(Du)\dx,$$
and
$$ \mathcal B_j
 \longrightarrow
 \mathcal B_{\alpha,\beta}:=
 \int_\alpha^\beta\left(
 Ns^{p^*-1}|E_s|
 +\gamma(N-p)s^{p-1}
 \int_{E_s}\frac{1}{r^p}\dx
 \right)\ds.$$

We next estimate $L_j(\alpha)$ as $\alpha\to0^+$.
For $\alpha>0$ sufficiently small, set
\[
 R_\alpha:=\alpha^{-\frac{1}{\mu_2}}.
\]
Since
\[
 \frac{\alpha}{2}\le u\le2\alpha
 \quad\text{on }\partial E_{j,\alpha}
\]
for sufficiently large $j$, the positivity of $u$ and
\eqref{eq:asymp} imply that
\[
 \frac{R_\alpha}{C}\le r\le CR_\alpha
 \quad\text{on }\partial E_{j,\alpha},
 \qquad E_{j,\alpha}\subset\Wulff_{CR_\alpha}.
\]
By \eqref{eq:flux}, the gradient estimates in \eqref{eq:asymp}
and the $C^1$ convergence on the unmodified annulus, we have
\begin{equation}\label{eq:low}
 \begin{aligned}
 \limsup_{j\to\infty}L_j(\alpha)
 &\le\limsup_{j\to\infty}
 N|E_{j,\alpha}|
 \sup_{\partial E_{j,\alpha}}b_j^p\\
 &\le CR_\alpha^{N-p-p\mu_2}\\
 &=C\alpha^{p-\frac{N-p}{\mu_2}},
 \end{aligned}
\end{equation}
where $C>0$ is independent of $\alpha$ and $\beta$.
Since $\mu_2>\frac{N-p}{p}$, we have
\[
 p-\frac{N-p}{\mu_2}>0.
\]

Fix $0<c<d<\infty$ and choose $\alpha<c<d<\beta$.
By Proposition~\ref{prop:hardy}, $\Gap_j(s)\ge0$.
Combining \eqref{eq:bulk} and \eqref{eq:low}, we obtain
\begin{equation}\label{eq:mid}
 \frac{p\gamma}{p-1} c^{p-1}
 \limsup_{j\to\infty}\int_c^d\Gap_j(s)\ds
 \le C\alpha^{p-\frac{N-p}{\mu_2}}
 +\frac{p}{p-1}\left(\frac{N-p}{p}\En-\mathcal B_{\alpha,\beta}\right).
\end{equation}

On the other hand, taking $\eta=u$ in \eqref{eq:weak} gives
\[
 \En=\gamma\int_{\RN}\frac{u^p}{r^p}\dx
 +\int_{\RN}u^{p^*}\dx.
\]
Therefore, by the layer-cake formula and the identity
$\frac{N}{p^*}=\frac{N-p}{p}$, we obtain
\begin{equation}\label{eq:cancellation}
 \begin{aligned}
 \lim_{\alpha\downarrow0,\,\beta\uparrow\infty}
 \mathcal B_{\alpha,\beta}
 &=\frac{N}{p^*}\int_{\RN}u^{p^*}\dx
 +\frac{\gamma(N-p)}{p}
 \int_{\RN}\frac{u^p}{r^p}\dx\\
 &=\frac{N-p}{p}\left(
 \int_{\RN}u^{p^*}\dx
 +\gamma\int_{\RN}\frac{u^p}{r^p}\dx
 \right)\\
 &=\frac{N-p}{p}\En.
 \end{aligned}
\end{equation}

\medskip
\noindent\textbf{Step 3. Anisotropic radial symmetry.}\par\nobreak

By the cutoff construction, \eqref{eq:dualconv} and
\eqref{eq:asymp}, there exists a constant $R_c>0$,
independent of $\alpha$ and $\beta$, such that for all
sufficiently large $j$,
\[
 E_{j,s}\subset\left\{u>\frac{c}{2}\right\}
 \subset\{r_j<R_c\}
 \quad\text{for all }s\in[c,d].
\]

Let $X\in C_c^\infty(\RN,\RN)$ satisfy $\Div X=0$.
Since $\phi_{j,s}\in H_0^1(E_{j,s})$, integration by parts gives
\[
 \int_{E_{j,s}}D\phi_{j,s}\cdot X\dx
 =-\int_{E_{j,s}}\phi_{j,s}\Div X\dx=0.
\]
Consequently, by \eqref{eq:gain} and the Cauchy--Schwarz
inequality, we have for every regular value $s\in[c,d]$
\begin{equation}\label{eq:test}
 \begin{aligned}
 \left|\int_{E_{j,s}}D\rho_j\cdot X\dx\right|
 &=\left|\int_{E_{j,s}}
 (D\phi_{j,s}+D\rho_j)\cdot X\dx\right|\\
 &\le\|X\|_{L^2(\RN)}
 \left(\int_{E_{j,s}}
 |D\phi_{j,s}+D\rho_j|^2\dx\right)^{\frac{1}{2}}\\
 &\le\left(\frac{R_c^{p+2}}{p\lambda_0}\right)^{\frac{1}{2}}
 \|X\|_{L^2(\RN)}\Gap_j(s)^{\frac{1}{2}}.
 \end{aligned}
\end{equation}

Define the truncation function
\[
 h_{c,d}(t):=\min\{(t-c)_+,d-c\}
 =\int_c^d\mathbf{1}_{\{t>s\}}\ds.
\]
Integrating \eqref{eq:test} over $[c,d]$ and applying
Fubini's theorem and the Cauchy--Schwarz inequality, we obtain
\begin{align*}
 &\left|\int_{\RN}h_{c,d}(v_j)D\rho_j\cdot X\dx\right|^2\\
 &\qquad=\left|\int_c^d\int_{E_{j,s}}
 D\rho_j\cdot X\dx\ds\right|^2\\
 &\qquad\le\frac{R_c^{p+2}(d-c)}{p\lambda_0}
 \|X\|_{L^2(\RN)}^2\int_c^d\Gap_j(s)\ds.
\end{align*}
By the construction of $v_j$, we have
\[
 h_{c,d}(v_j)\to h_{c,d}(u)
 \quad\text{uniformly in }\RN.
\]
Letting first $j\to\infty$ with $\alpha,\beta$ fixed
and then $\alpha\downarrow0$, $\beta\uparrow\infty$,
we deduce from \eqref{eq:dualconv}, \eqref{eq:mid},
\eqref{eq:cancellation} and $\gamma>0$ that
\begin{equation}\label{eq:solenoidal}
 \int_{\RN}h_{c,d}(u)D\rho\cdot X\dx=0
 \quad\text{whenever }\Div X=0.
\end{equation}

For any $\eta\in C_c^\infty(\{c<u<d\})$ and $1\le i,k\le N$,
choose
\[
 X=e_k\partial_i\eta-e_i\partial_k\eta,
\]
where $e_i$ and $e_k$ denote the standard coordinate vectors.
Clearly, $\Div X=0$. Since $h_{c,d}(u)=u-c$ in $\{c<u<d\}$,
it follows from \eqref{eq:solenoidal} that
\begin{align*}
 0
 &=\int_{\RN}(u-c)
 \big(\partial_k\rho\,\partial_i\eta
 -\partial_i\rho\,\partial_k\eta\big)\dx\\
 &=-\int_{\RN}
 \big(\partial_i u\,\partial_k\rho
 -\partial_k u\,\partial_i\rho\big)\eta\dx.
\end{align*}
By continuity and the arbitrariness of $c,d$, we conclude that
\[
 \partial_i u\,\partial_k\rho
 -\partial_k u\,\partial_i\rho=0
 \quad\text{in }\mathcal O,\qquad 1\le i,k\le N.
\]
Since $D\rho=rDr\ne0$ in $\mathcal O$, we have
\[
 Du(x)\parallel Dr(x)
 \quad\text{for all }x\in\mathcal O.
\]
Thus all tangential derivatives of $u$ along each Wulff sphere
vanish. By the connectedness of $\partial\Wulff_R$ for every
$R>0$, there exists a positive function $U\in C^1(0,\infty)$
such that
\[
 u(x)=U(r(x))=U(H^\circ(x)).
\]

\medskip
\noindent\textbf{Step 4. Strict monotonicity and uniqueness up
to dilation.}\par\nobreak

By \eqref{eq:dual}, we have
\[
 A_p(Dr)=\frac{x}{r},\qquad
 A_p(Du)=|U'|^{p-2}U'\frac{x}{r}.
\]
Taking $\eta(r)$ with $\eta\in C_c^\infty(0,\infty)$ as a
test function in \eqref{eq:weak} and using
$|\Wulff_R|=|\Wulff_1|R^N$, we obtain
\[
 \int_0^\infty r^{N-1}|U'|^{p-2}U'\eta'\,dr
 =\int_0^\infty r^{N-1}
 \left(\frac{\gamma}{r^p}U^{p-1}
 +U^{p^*-1}\right)\eta\,dr.
\]
Consequently, $U$ satisfies
\begin{equation}\label{eq:radial}
 -\big(r^{N-1}|U'|^{p-2}U'\big)'
 =r^{N-1}\left(\frac{\gamma}{r^p}U^{p-1}
 +U^{p^*-1}\right)
 \quad\text{in }(0,\infty).
\end{equation}

Set $J(r):=r^{N-1}|U'|^{p-2}U'$. By \eqref{eq:radial},
\[
 J'(r)<0\quad\text{for all }r>0.
\]
If $J(r_0)\ge0$ for some $r_0>0$, then
$J(r)>0$ for all $r\in(0,r_0)$, which implies that
$U'(r)>0$ in $(0,r_0)$. This contradicts
$\lim_{r\downarrow0}U(r)=+\infty$. Hence
\[
 U'(r)<0\quad\text{for all }r>0.
\]

We next establish the uniqueness of $U$ up to dilation.
Introducing the Emden--Fowler transformation
\[
 t=\log r,\qquad
 y(t)=r^{\frac{N-p}{p}}U(r),\qquad
 z(t)=r^{\frac{N(p-1)}{p}}|U'(r)|^{p-2}U'(r),
\]
we deduce from \eqref{eq:radial} that
\begin{equation}\label{eq:system}
 \begin{cases}
 \displaystyle\dot y=\frac{N-p}{p}y+|z|^{\frac{2-p}{p-1}}z,\\[2mm]
 \displaystyle\dot z=-\frac{N-p}{p}z-\gamma y^{p-1}-y^{p^*-1}.
 \end{cases}
\end{equation}
By \eqref{eq:asymp}, we have
\[
 |y(t)|\le Cr^{\frac{N-p}{p}-\mu_i},\qquad
 |z(t)|\le Cr^{\left(\frac{N-p}{p}-\mu_i\right)(p-1)},
\]
with $i=1$ as $r\to0^+$ and $i=2$ as $r\to\infty$.
Since $\mu_1<\frac{N-p}{p}<\mu_2$, it follows that
\[
 \lim_{t\to\pm\infty}(y(t),z(t))=(0,0).
\]

Consider the Hamiltonian associated with \eqref{eq:system}
\[
 \mathcal H(y,z):=
 \frac{N-p}{p}yz+\frac{p-1}{p}|z|^{\frac{p}{p-1}}
 +\frac{\gamma y^p}{p}
 +\frac{y^{p^*}}{p^*}.
\]
A direct computation implies
\[
 \frac{d}{dt}\mathcal H(y(t),z(t))=0.
\]
Consequently,
\[
 \mathcal H(y(t),z(t))\equiv0
 \quad\text{in }\R.
\]

Since $y>0$ in $\R$ and $\lim_{t\to\pm\infty}y(t)=0$,
there exists $t_0\in\R$ such that
\[
 y(t_0)=\max_{t\in\R}y(t),\qquad \dot y(t_0)=0.
\]
Combining \eqref{eq:system} with
$\mathcal H(y(t_0),z(t_0))=0$, we obtain
\[
 \begin{cases}
 \displaystyle z(t_0)=-\left(\frac{N-p}{p}y(t_0)\right)^{p-1},\\[2mm]
 \displaystyle y(t_0)^{p^*-p}=\frac{p^*}{p}\left(\left(\frac{N-p}{p}\right)^p-\gamma\right).
 \end{cases}
\]
Up to a translation in $t$, we may assume that $t_0=0$.
Therefore, all normalized trajectories satisfy the same
initial conditions
\[
 \begin{cases}
 y(0)=\displaystyle\left[
 \frac{p^*}{p}\left(\left(\frac{N-p}{p}\right)^p-\gamma\right)
 \right]^{\frac{1}{p^*-p}},\\[3mm]
 \displaystyle z(0)=-\left(\frac{N-p}{p}y(0)\right)^{p-1}.
 \end{cases}
\]
Since $y>0$ and $z<0$ in $\R$, the vector field associated
with \eqref{eq:system} is locally Lipschitz continuous along
these trajectories. By the uniqueness theorem for ordinary
differential equations, all normalized trajectories coincide.

Returning to the original variables, a translation by
$\log\lambda$ corresponds to the dilation
\[
 U(r)\longmapsto\lambda^{\frac{N-p}{p}}U(\lambda r).
\]
Hence the normalized profile $U$ is uniquely determined by
\[
 U(1)=\left[\frac{p^*}{p}\left(\left(\frac{N-p}{p}\right)^p-\gamma\right)
 \right]^{\frac{1}{p^*-p}},
 \qquad U'(1)=-\frac{N-p}{p}U(1).
\]

Finally, the existence of a positive finite-energy solution
follows from \cite[Theorem~5.1]{EMSV}. By the dilation
invariance of \eqref{eq:main}, every positive finite-energy
solution is of the form
\[
 u_\lambda(x)=\lambda^{\frac{N-p}{p}}
 U\big(\lambda H^\circ(x)\big),\qquad \lambda>0.
\]
This completes the proof of Theorem~\ref{thm:main}.
\end{proof}

\begin{proof}[Proof of Corollary~\ref{cor:extremal}]
By \cite[Theorem~5.1]{EMSV}, there exists a positive weak
solution of \eqref{eq:main} attaining $\Sc$.
In view of Theorem~\ref{thm:main} and the dilation invariance
of the quotient in \eqref{eq:constant}, every positive
finite-energy weak solution of \eqref{eq:main} attains $\Sc$.

Let $v\in\Dsp\setminus\{0\}$ be an arbitrary critical point
of $\mathcal J_{\gamma,H}$. Since
$\langle\mathcal J_{\gamma,H}'(v),v\rangle=0$, we have
\[
 \int_{\RN}\left(
 H^p(Dv)-\frac{\gamma|v|^p}{[H^\circ(x)]^p}
 \right)\dx
 =\int_{\RN}|v|^{p^*}\dx.
\]
It follows from \eqref{eq:constant} that
\[
 \Sc\le
 \frac{\displaystyle\int_{\RN}|v|^{p^*}\dx}
 {\displaystyle\left(\int_{\RN}|v|^{p^*}\dx
 \right)^{\frac{p}{p^*}}}
 =\left(\int_{\RN}|v|^{p^*}\dx\right)^{\frac{p}{N}}.
\]
Consequently,
\begin{align*}
 \mathcal J_{\gamma,H}(v)
 &=\left(\frac{1}{p}-\frac{1}{p^*}\right)
 \int_{\RN}|v|^{p^*}\dx\\
 &=\frac{1}{N}\int_{\RN}|v|^{p^*}\dx\\
 &\ge\frac{1}{N}\Sc^{\frac{N}{p}}.
\end{align*}
Since every positive solution $u$ attains $\Sc$, equality
holds for $v=u$. Therefore,
\[
 \mathcal J_{\gamma,H}(u)
 =\min_{\substack{v\in\Dsp\setminus\{0\}\\
 \mathcal J_{\gamma,H}'(v)=0}}
 \mathcal J_{\gamma,H}(v)
 =\frac{1}{N}\Sc^{\frac{N}{p}},
\]
which completes the proof.
\end{proof}

\medskip
\noindent{\bf AI declaration.} The authors acknowledge the use of ChatGPT in the preparation of this manuscript for language polishing and exploratory checking. The formulation of the main results, and the major proof ideas and decisions were human-generated; the authors retained control of the proof strategy and mathematical judgment throughout. The authors take full responsibility for the content and mathematical correctness of the manuscript.

\medskip
\noindent{\bf Acknowledgment.} The  research of Y. Li is is supported by the NSFC (grant No. 12401132).


\begin{thebibliography}{99}
\bibitem{AFP}
B. Abdellaoui, V. Felli and I. Peral,
\href{https://boa.unimib.it/handle/10281/2857}{\emph{Existence and nonexistence results for quasilinear elliptic equations involving the $p$-Laplacian}},
Boll. Unione Mat. Ital. Sez. B Artic. Ric. Mat. (8) \textbf{9} (2006), 445--484.

\bibitem{AFLT}
A. Alvino, V. Ferone, G. Trombetti and P.-L. Lions,
\href{https://doi.org/10.1016/S0294-1449(97)80147-3}{\emph{Convex symmetrization and applications}},
Ann. Inst. H. Poincar\'e C Anal. Non Lin\'eaire \textbf{14} (1997), 275--293.

\bibitem{ACF}
C. A. Antonini, G. Ciraolo and A. Farina,
\href{https://doi.org/10.1007/s00208-022-02500-x}{\emph{Interior regularity results for inhomogeneous anisotropic quasilinear equations}},
Math. Ann. \textbf{387} (2023), 1745--1776.

\bibitem{ACG}
C. A. Antonini, G. Ciraolo and M. Gatti,
\emph{On the anisotropic critical $p$-Laplace equation: classification, decomposition, and stability results},
preprint (2026), \href{https://arxiv.org/abs/2604.13758}{arXiv:2604.13758}.

\bibitem{Aubin}
T. Aubin,
\href{https://doi.org/10.4310/jdg/1214433725}{\emph{Probl\`emes isop\'erim\'etriques et espaces de Sobolev}},
J. Differential Geom. \textbf{11} (1976), 573--598.

\bibitem{BC}
C. Bianchini and G. Ciraolo,
\href{https://doi.org/10.1080/03605302.2018.1475488}{\emph{Wulff shape characterizations in overdetermined anisotropic elliptic problems}},
Comm. Partial Differential Equations \textbf{43} (2018), 790--820.

\bibitem{CGS}
L. A. Caffarelli, B. Gidas and J. Spruck,
\href{https://doi.org/10.1002/cpa.3160420304}{\emph{Asymptotic symmetry and local behavior of semilinear elliptic equations with critical Sobolev growth}},
Comm. Pure Appl. Math. \textbf{42} (1989), 271--297.

\bibitem{CL}
W. Chen and C. Li,
\href{https://doi.org/10.1215/S0012-7094-91-06325-8}{\emph{Classification of solutions of some nonlinear elliptic equations}},
Duke Math. J. \textbf{63} (1991), 615--622.

\bibitem{CFR}
G. Ciraolo, A. Figalli and A. Roncoroni,
\href{https://doi.org/10.1007/s00039-020-00535-3}{\emph{Symmetry results for critical anisotropic $p$-Laplacian equations in convex cones}},
Geom. Funct. Anal. \textbf{30} (2020), 770--803.

\bibitem{DMMS}
L. Damascelli, S. Merch\'an, L. Montoro and B. Sciunzi,
\href{https://doi.org/10.1016/j.aim.2014.08.004}{\emph{Radial symmetry and applications for a problem involving the $-\Delta_p(\cdot)$ operator and critical nonlinearity in $\RN$}},
Adv. Math. \textbf{265} (2014), 313--335.

\bibitem{EMSV}
F. Esposito, L. Montoro, B. Sciunzi and D. Vuono,
\href{https://doi.org/10.1007/s00526-024-02682-z}{\emph{Asymptotic behaviour of solutions to the anisotropic doubly critical equation}},
Calc. Var. Partial Differential Equations \textbf{63} (2024), Paper No.~77, 44 pp.

\bibitem{FZ}
A. Figalli and Y. R.-Y. Zhang,
\href{https://doi.org/10.4171/AIHPC/195}{\emph{An anisotropic Serrin problem in general domains}},
Ann. Inst. H. Poincar\'e C Anal. Non Lin\'eaire (2026), published online,
\href{https://doi.org/10.4171/AIHPC/195}{doi:10.4171/AIHPC/195}.

\bibitem{GNN}
B. Gidas, W.-M. Ni and L. Nirenberg,
\emph{Symmetry of positive solutions of nonlinear elliptic equations in $\R^n$},
in \emph{Mathematical Analysis and Applications, Part A},
Adv. Math. Suppl. Stud. \textbf{7A}, Academic Press, New York, 1981, 369--402.

\bibitem{GPSY}
J. G\'omez-Serrano, J. Park, J. Shi and Y. Yao,
\href{https://doi.org/10.1215/00127094-2021-0002}{\emph{Symmetry in stationary and uniformly rotating solutions of active scalar equations}},
Duke Math. J. \textbf{170} (2021), 2957--3038.

\bibitem{GV}
M. Guedda and L. V\'eron,
\href{https://doi.org/10.1016/0022-0396(88)90068-X}{\emph{Local and global properties of solutions of quasilinear elliptic equations}},
J. Differential Equations \textbf{76} (1988), 159--189.

\bibitem{HX}
C.-J. He and C.-L. Xiang,
\href{https://doi.org/10.5186/aasfm.2016.4110}{\emph{Uniqueness of positive radial solutions to singular critical growth quasilinear elliptic equations}},
Ann. Acad. Sci. Fenn. Math. \textbf{41} (2016), 143--166.

\bibitem{Le}
P. Le,
\emph{Critical anisotropic $p$-Laplace equations without finite energy: classification and a Schoen-type Harnack inequality},
preprint (2026), \href{https://arxiv.org/abs/2610.00337}{arXiv:2610.00337}.

\bibitem{OSV}
F. Oliva, B. Sciunzi and G. Vaira,
\href{https://doi.org/10.1016/j.matpur.2020.06.004}{\emph{Radial symmetry for a quasilinear elliptic equation with a critical Sobolev growth and Hardy potential}},
J. Math. Pures Appl. (9) \textbf{140} (2020), 89--109.

\bibitem{Sciunzi}
B. Sciunzi,
\href{https://doi.org/10.1016/j.aim.2015.12.028}{\emph{Classification of positive $D^{1,p}(\RN)$-solutions to the critical $p$-Laplace equation in $\RN$}},
Adv. Math. \textbf{291} (2016), 12--23.

\bibitem{Talenti}
G. Talenti,
\href{https://doi.org/10.1007/BF02418013}{\emph{Best constant in Sobolev inequality}},
Ann. Mat. Pura Appl. (4) \textbf{110} (1976), 353--372.

\bibitem{Terracini}
S. Terracini,
\href{https://doi.org/10.57262/ade/1366896239}{\emph{On positive entire solutions to a class of equations with a singular coefficient and critical exponent}},
Adv. Differential Equations \textbf{1} (1996), 241--264.

\bibitem{Vetois}
J. V\'etois,
\href{https://doi.org/10.1016/j.jde.2015.08.041}{\emph{A priori estimates and application to the symmetry of solutions for critical $p$-Laplace equations}},
J. Differential Equations \textbf{260} (2016), 149--161.

\bibitem{Xiang}
C.-L. Xiang,
\href{https://doi.org/10.1016/j.jde.2015.05.007}{\emph{Asymptotic behaviors of solutions to quasilinear elliptic equations with critical Sobolev growth and Hardy potential}},
J. Differential Equations \textbf{259} (2015), 3929--3954.

\bibitem{XiangGrad}
C.-L. Xiang,
\href{https://arxiv.org/abs/1502.03968}{\emph{Gradient estimates for solutions to quasilinear elliptic equations with critical Sobolev growth and Hardy potential}},
Acta Math. Sci. Ser. B (Engl. Ed.) \textbf{37} (2017), 58--68.

\bibitem{Zhang}
Y. R.-Y. Zhang,
\emph{Critical $p$-Laplace equations with monotone coefficients: Liouville classification and a Schoen-type Harnack inequality},
preprint (2026), \href{https://arxiv.org/abs/2608.09113}{arXiv:2608.09113}.
\end{thebibliography}
\end{document}